\documentclass[11pt]{article}
\usepackage{latexsym, amsfonts, amscd, amssymb, verbatim, amsmath,
enumerate}

\allowdisplaybreaks

\renewcommand{\baselinestretch}{1.19}

\newtheorem{theorem}{Theorem}[section]

\newtheorem{definition}{Definition}[section]

\newtheorem{lemma}{Lemma}[section]
\newtheorem{remark}{Remark}[section]

\newtheorem{example}{Example}[section]

\newcommand{\proofbox}{\hspace{\fill}{$\Box$}}
\newenvironment{proof}{\textbf{Proof}.}{\proofbox}

\def\bar{\overline}
\date{}

\numberwithin{equation}{section}

\begin{document}

\title{Regularity of Lagrange Multipliers and Second-Order Optimality Conditions for Infinite-Horizon Parabolic Optimal Control Problems with Mixed Pointwise Constraints} 
	
\author{Huynh Khanh\footnote{Department of Mathematics, FPT University, Hoa Lac Hi-Tech Park, Hanoi, Vietnam; email: khanhh@fe.edu.vn}}
	
\maketitle
	
	
\noindent {\bf Abstract.} {\small In this paper, a class of infinite-horizon optimal control problems governed by semilinear parabolic equations with mixed pointwise constraints is considered.  We establish conditions under which the first- and second-order optimality conditions are of KKT-type, and the associated  Lagrange multipliers belong to $L^p$-spaces.  
Furthermore, we derive two second-order sufficient optimality conditions, covering both the presence and absence of Tikhonov regularization.
	
\medskip
	
\noindent {\bf  Key words.} Infinite horizon, semilinear parabolic control, mixed  constraints, optimality conditions of KKT-type, regularity of Lagrange multipliers, second-order sufficient optimality condition
	
\noindent {\bf AMS Subject Classifications.} 35K58, 35Q93, 49J50,   49K20
	

\section{Introduction}
	
Let $\Omega \subset \mathbb R^N$, $N \in \{2, 3\}$, be a bounded domain with boundary $\Gamma=\partial \Omega$ of class $C^2$. Let $H = L^2(\Omega)$ and $D = H^2(\Omega) \cap H_0^1(\Omega)$. 
We consider the following infinite-horizon optimal control problem: find a control function $u\in L^2(Q_\infty) \cap  L^\infty(Q_\infty)$  and the corresponding state $y\in W^{1,1}_2(0, \infty; D, H) \cap  L^\infty(Q_\infty)$ which solve
\begin{align}
    &J(y, u):=\int_0^\infty \int_\Omega L(x, t,  y(x, t), u(x, t)) dxdt\to\inf,  \label{P1}\\
    &{\rm s.t.}\notag\\
    &\frac{\partial y}{\partial t} +Ay + f(x, t, y) =  u\quad \text{in} \ Q_\infty := \Omega  \times (0, \infty), \label{P2} \\
    &y = 0 \quad \text{on} \ \Sigma_\infty :=\Gamma\times (0, \infty), \quad y(x, 0)=y_0(x) \quad \text{in} \ \Omega,  \label{P3}\\
    &a \le g(x, t, y(x, t),  u(x,t))\le b \quad \text{a.a.} \ (x, t)\in Q_\infty, \label{P4}
\end{align} where $a, b \in \mathbb R$ with $a \le 0 < b$,  $y_0\in L^\infty(\Omega) \cap H_0^1(\Omega)$,  $A$ is a second-order elliptic operator of the form 
\begin{align}
\label{elliptic}
Ay =:  - \sum_{i,j = 1}^N D_j\left(a_{ij}\left( x \right) D_i y \right),
\end{align}  
and the functions $L:Q_\infty \times {\mathbb R} \times {\mathbb R} \to {\mathbb R}$,  $f: \Omega \times [0, \infty) \times {\mathbb R} \to {\mathbb R}$ and $g: \Omega\times[0, \infty)\times \mathbb{R}\times \mathbb{R}\to\mathbb{R}$.

\medskip

Infinite-horizon optimal control problems arise naturally in various applications, including mathematical biology, economics, ecology, and the long-term management of spatially distributed dynamical systems; see for instance, \cite{Brock-2008, Brock-2014, Carlson-1991}. A common feature of these applications is that the underlying systems evolve over an indefinite period, without a naturally prescribed terminal time. This makes an infinite time horizon more appropriate than a finite one. In \cite{Carlson-1991}, Carlson et al. emphasize the importance of the infinite time horizon for problems in mathematical biology and illustrate applicability through several examples.  Brock and Xepapadeas \cite{Brock-2008} developed a framework for the local stability analysis of infinite-horizon recursive optimal control problems governed by semilinear parabolic equations of reaction-diffusion type. Their theoretical framework was illustrated through applications to the optimal management of spatially connected shallow lakes and two harvesting models involving spatially interconnected renewable resources.

\vspace{0.1cm}

Extensive research has been devoted to infinite-horizon optimal control problems governed by ordinary differential equations; see, for example, \cite{Aseev-2004, Aseev-2018, Basco-2018, Cannarsa-2018, Carlson-1991} and the references therein. By comparison, relatively few studies have addressed optimal control problems governed by partial differential equations (PDEs) over an infinite time horizon. Nevertheless, in recent years, there has been growing interest in infinite-horizon optimal control problems governed by parabolic equations; see, for example, \cite{BociuCasas2026, CasasKunisch2022, CasasKunisch2023, Casas2026.2}. Among these papers, Casas and Kunisch \cite{CasasKunisch2022, CasasKunisch2023} established first- and second-order optimality conditions for several classes of such problems, including those involving control constraints. Bociu and Casas \cite{BociuCasas2026} investigated first-order necessary and second-order sufficient optimality conditions for semilinear parabolic problems with pointwise state constraints. To the best of our knowledge, infinite-horizon parabolic optimal control problems involving mixed pointwise state-control constraints remain largely unexplored.

\vspace{0.1cm}

It is known that necessary optimality conditions and regularity of multipliers play an important role in characterizing optimal solutions. They also provide a theoretical foundation for developing numerical methods based on the associated optimality systems. Furthermore, second-order sufficient optimality conditions are essential for establishing the local optimality of stationary points, and in many cases, for analyzing the convergence and error estimates of numerical approximations. These considerations motivate us to investigate first- and second-order necessary optimality conditions, regularity of multipliers, as well as second-order sufficient optimality conditions for the problem (\ref{P1})-(\ref{P4}).

\vspace{0.1cm}

Mixed pointwise constraints in parabolic optimal control problems over a finite time horizon have been investigated in recent years; see, for instance, \cite{Khanh-2024, Khanh-2024.1, Khanh-2025}. However, extending the analysis to the infinite-horizon setting is not straightforward. In this paper, we establish first- and second-order optimality conditions and study the regularity of the associated Lagrange multipliers for the problem (\ref{P1})-(\ref{P4}), which is governed by a semilinear parabolic equation with mixed pointwise constraints. To establish these results, we reformulate the original problem as a mathematical programming problem in suitable Banach spaces for which the Robinson constraint qualification holds. This enables us to derive first- and second-order necessary optimality conditions of KKT type.

\vspace{0.1cm}

It is worth noting that the control variable in our setting belongs to $L^2(Q_\infty)\cap L^\infty(Q_\infty)$ and the mixed constraint is formulated in the same space. Consequently, the associated Lagrange multiplier, in principle, lies in  the dual space  $(L^2(Q_\infty)\cap L^\infty(Q_\infty))^*$ and can, in general, only be represented as the sum of an $L^2(Q_\infty)$-function and a finitely additive measure in $(L^\infty(Q_\infty))^*$, rather than as a function belonging to a standard $L^p(Q_\infty)$ space. In the present paper, by direct arguments and exploiting higher regularity results for parabolic equations (see Lemmas~\ref{Lemma-stateEq} and Lemma~\ref{Lemma-AE}), we show that under certain conditions, both the adjoint variable and the Lagrange multiplier associated with the mixed constraint can be identified with functions in $W^{1,1}_2(0,\infty;D,H) \cap L^\infty(Q_\infty)$ and $L^2(Q_\infty)\cap L^\infty(Q_\infty)$, respectively.

\vspace{0.15cm}

The paper is organized as follows. Section 2 is devoted to regularity of the state equation. The existence of regular  multipliers and second-order necessary optimality conditions are provided in Section 3. Section 4 presents two second-order sufficient optimality conditions. We first establish a quadratic growth condition with respect to the control variable in the presence of Tikhonov regularization. We then address the case without Tikhonov regularization, where a modified critical cone and direct estimates based on the Lagrange function are employed to establish a quadratic growth condition with respect to the state variable.


\section{Regularity of the state equation}

 As above, we assume that $\partial \Omega$ is of class $C^2$, and set $H=L^2(\Omega)$, $V=H_0^1(\Omega)$ and $D= H^2(\Omega)\cap H_0^1(\Omega)$. The norm and the scalar product in $H$ are denoted by $|\cdot|$ and $(\cdot, \cdot)$,  respectively. It is known that the embeddings 
$
D\hookrightarrow V\hookrightarrow H
$ are compact and each space is dense in the following one. We denote by $C(\bar \Omega)$ the space of continuous functions on $\bar \Omega$, and by $C^1(\bar \Omega)$ the space of continuously differentiable functions on $\Omega$ whose first-order partial derivatives and the functions themselves extend continuously to $\bar \Omega$.  Throughout the paper, we assume that 
\begin{align}
    p > \frac{4}{4 - N}, \quad N \in \{2, 3\}. 
\end{align}
Let $H^{-1}(\Omega)$ be the dual of $H_0^1(\Omega)$. For $0 < T \le \infty$, we define the following function spaces:
\begin{align*}
&W(0, T)= \Big\{y\in L^2(0, T; H^1_0(\Omega)): \frac{\partial y}{\partial t}\in L^2(0, T; H^{-1}(\Omega))\Big\},\\
&W^{1,1}_2(0, T; D, H) = \Big\{y\in L^2(0, T; D): \frac{\partial y}{\partial t}\in L^2(0, T; H) \Big\},\\
&U= L^2(Q_\infty) \cap L^\infty(Q_\infty),\\ 
&Y = \Big\{ y \in W^{1,1}_2(0, \infty; D, H) \cap L^\infty(Q_\infty): \  \frac{\partial y}{\partial t} + Ay \in L^2(Q_\infty) \cap L^p(0, \infty; H) \Big\}.
\end{align*} 
Then $Y$ is a Banach space with respect to the following graph norm: for each $y \in Y$, 
\begin{align*}
    \|y\|_Y:= \|y\|_{W^{1,1}_2(0, \infty; D, H)} + \|y\|_{L^\infty(Q_\infty)} +  \Big\|\frac{\partial y}{\partial t} + Ay\Big\|_{L^2(Q_\infty)} +  \Big\|\frac{\partial y}{\partial t} + Ay\Big\|_{L^p(0, \infty; H)}.
\end{align*}

Recall that given  $y_0\in H$ and $u\in L^2(0, \infty; H)$,  a function $y: Q_\infty \to \mathbb{R}$ is said to be a {\it weak solution} of the semilinear parabolic equation \eqref{P2}-\eqref{P3} if for every $T > 0$, the restriction of $y$ to $Q_T := \Omega \times (0, T)$ belongs to $W(0, T) \cap L^\infty(Q_T)$ and satisfies the following equation in the variational sense:
\begin{align}
\label{STTH}
    \frac{\partial y}{\partial t} +Ay + f(x, t, y) =  u \quad \text{in} \ Q_T, \quad y = 0 \quad \text{on} \ \Sigma_T :=\Gamma\times (0, T), \quad y(0)=y_0 \quad \text{in} \ \Omega,  
\end{align}
or equivalently,  
\begin{align}
\label{STTH.0}
    \left\langle \frac{\partial y}{\partial t}, v \right\rangle_{V^*, V} + \sum_{i,j=1}^n\int_\Omega a_{ij}D_iy D_j v dx +   \int_\Omega f(x, t, y) v dx = \int_\Omega u v dx \quad \forall v\in H_0^1(\Omega), 
\end{align} a.a. $t\in (0, T)$ and $y(0)=y_0$. 
\begin{definition}
\label{Def.Sol}
 Let $y: Q_\infty \to \mathbb{R}$ be a weak solution of the semilinear parabolic equation \eqref{P2}-\eqref{P3}. We say that $y$ is a strong solution of \eqref{P2}-\eqref{P3} if $y \in W^{1,1}_2(0, \infty; D, H)$ and 
 \begin{align}
 \label{Sp0}
     \frac{\partial y}{\partial t} +Ay + f(x, t, y) =  u \quad a.a. \ (x, t) \in Q_\infty, \quad y(x, 0)=y_0(x) \quad a.a. \ x \in \Omega. 
 \end{align}
\end{definition}
From now on a  solution to \eqref{P2}-\eqref{P3} is understood a strong solution. The existence of strong solutions is provided in Lemma \ref{Lemma-stateEq}.

Let us make the following assumptions which are related to the state equation. 

\noindent $(H1)$ Coefficients ${a_{ij}}=a_{ji} \in C^1(\bar \Omega)$ for every $1 \le i,j \le N$, satisfy the uniform ellipticity conditions, i.e.,  there exists a number $\alpha > 0$ such that $\alpha {\left| \xi  \right|^2} \le \sum\limits_{i,j = 1}^N {{a_{ij}}\left( x \right){\xi _i}{\xi _j}}$ for all $\xi  \in {{\mathbb R}^N}$ and for a.a. $x \in \Omega$. 

\noindent $(H2)$ The mapping $f:Q_\infty \times {\mathbb R} \to {\mathbb R}$ is a Carathéodory function of class $C^2$ with respect
to the last variable, such that $f(x, t, 0) = 0$ and $f_y(x, t, y)\geq 0$ for all $y \in \mathbb R$ and for a.a. $(x, t) \in Q_\infty$. Furthermore,  for each $M>0$, there exists $k_{f, M}>0$ such that for a.a. $(x, t) \in Q_\infty$, 
\begin{align}\label{SPhi-LocalLip}
&|f_y(x, t, y)| + |f_{yy}(x, t, y)| \le k_{f, M}, \\
&|f(x, t, y_1)-f(x, t, y_2)|+ |f_y(x, t, y_1)-f_y(x, t, y_2)|+|f_{yy}(x, t, y_1) - f_{yy}(x, t, y_2)|\le k_{f, M}|y_1-y_2|, 
\end{align} for all $y, y_1, y_2$ satisfying $ |y|, |y_1|, |y_2|\le M$.

\begin{lemma}\label{Lemma-stateEq} Suppose that $(H1)$ and $(H2)$ are satisfied and $y_0\in L^\infty(\Omega)\cap H_0^1(\Omega)$. Then for each $u\in L^2(Q_\infty) \cap L^p(0, \infty; H)$, the state equation \eqref{P2}-\eqref{P3} has a unique  solution   $y\in Y$ and there exist positive constants $C_1>0$ and $C_2>0$ such that 
\begin{align}
    \|y\|_{L^\infty(Q_\infty)} &\le C_1 \left(\|u\|_{L^2(Q_\infty)}  + \|u\|_{L^p(0, \infty; H)} + \|y_0\|_{L^\infty(\Omega)}\right), \label{SKeyInq0} \\
    \left\|\frac{\partial y}{\partial t}\right\|_{L^2(0, \infty; H)} + \|y\|_{L^2(0, \infty; D)} &\le C_2\left(\|u\|_{L^2(Q_\infty)}  +\|y_0\|_{L^\infty(\Omega)} +\|y_0\|_V\right). \label{SKeyInq1}
\end{align}
\end{lemma}
\begin{proof}
    By a similar way as the proof of \cite[Theorem 2.4]{BociuCasas2026} (see also \cite[Theorem A.2 and Remark 5.2]{CasasKunisch2023}), for each  $u\in L^2(Q_\infty) \cap L^p(0, \infty; H)$, the state equation \eqref{P2}-\eqref{P3} has a unique weak solution $y\in W(0, \infty) \cap L^\infty(Q_\infty)$ such that $f(\cdot, \cdot, y)\in L^2(Q_\infty) \cap L^\infty(Q_\infty)$, the estimate \eqref{SKeyInq0} is fulfilled and the following estimates are satisfied:
    \begin{align}
        &\|y\|_{L^\infty(0, \infty; L^2(\Omega))} + \|y\|_{L^2(0, \infty; H_0^1(\Omega))} \le c_1 \left(\|y_0\|_{L^2(\Omega)} + \|u\|_{L^2(Q_\infty)}\right), \label{Sp1} \\
        &\|f(\cdot, \cdot, y)\|_{L^2(Q_\infty)} \le c_2 \|y\|_{L^2(Q_\infty)}, \quad \|f(\cdot, \cdot, y)\|_{L^p(0, \infty; H)} \le c_2 \|y\|_{L^p(0, \infty; H)},  \label{Sp2}
    \end{align}
    for some constants $c_1, c_2 > 0$. For every $T > 0$, we denote by $\left.y\right|_{Q_T}$ the restriction of $y$ to $Q_T = \Omega \times (0, T)$. Since $y$ is a weak solution to \eqref{P2}-\eqref{P3}, we have $\left.y\right|_{Q_T} \in W(0, T) \cap L^\infty(Q_T)$ and the equation  (\ref{STTH.0}) is satisfied for $\left.y\right|_{Q_T}$. Moreover, (\ref{STTH}) can be rewritten as follows:
\begin{align}
    \label{TTH-1}
    \frac{\partial y}{\partial t} +Ay  =  u - f(x, t, y) \quad \text{in} \ Q_T, \quad y = 0 \quad \text{on} \ \Sigma_T, \quad y(0)=y_0 \quad \text{in} \ \Omega. 
\end{align}
Note that the restriction of $u - f(\cdot, \cdot, y)$ to $Q_T$ belongs to $L^2(Q_T)$. Combining this with $y_0 \in H^1_0(\Omega)$, by \cite[Theorem 5, p. 360]{Evan}, we get $\left.y\right|_{Q_T} \in W^{1, 1}_2(0, T; D, H)\cap L^\infty(0, T; V)$.

    The proof is divided into several steps as follows.

\noindent \textbf{Step 1.} We show that $$y \in W^{1,1}_2(0, \infty; D, H) \cap L^\infty(0, \infty; V),$$ and consequently, $y \in Y$. 
Indeed, by applying the Galerkin's method and adapting the arguments used to establish estimate (48) in the proof of \cite[Theorem 5, p. 360]{Evan} (see \cite[Section 7.1.3, p. 362]{Evan}), we deduce that for each $T > 0$, 
\begin{align}
    \label{Sp3}
    \int_0^T \left\|\frac{\partial y}{\partial t}\right\|^2_{L^2(\Omega)} dt  + \sup\limits_{0 \le t \le T}\|y(t)\|^2_{H_0^1(\Omega)} \le c_3 \left(\|y_0\|^2_{H_0^1(\Omega)} + \|u - f(\cdot, \cdot, y)\|^2_{L^2(0, T; L^2(\Omega))}\right),
\end{align}
for some constant $c_3>0$ independent of $T$.  To justify the independence of $c_3$ from $T$, we note that \cite[Theorem 5, p. 360]{Evan} is established for a general elliptic operator $L$.  The proof of this theorem (see \cite[Section 7.1.3, p. 362]{Evan}) employs Gronwall's inequality to estimate 
the $L^2(0,T;H_0^1(\Omega))$-norm of the Galerkin approximations, which may lead to a constant depending on $T$.  In our setting, however, the operator $A$ defined by (\ref{elliptic}) contains no lower-order terms, namely, $b^i=c=0$. Consequently, the corresponding lower-order contributions in the energy estimate vanish, and the energy estimate for the Galerkin approximations can be derived directly from the coercivity of the associated bilinear form, without invoking Gronwall's inequality. Therefore, the resulting estimate involves only the ellipticity constant, the relevant bounds on the coefficients and the data, but not the length of the time interval. This yields a constant $c_3$ independent of $T$.

Since $\|u - f(\cdot, \cdot, y)\|^2_{L^2(0, T; L^2(\Omega))} \le \|u - f(\cdot, \cdot, y)\|^2_{L^2(0, \infty; L^2(\Omega))} < \infty$, we have from (\ref{Sp3}) that 
\begin{align}
    \label{Sp4}
    \int_0^T \left\|\frac{\partial y}{\partial t}\right\|^2_{L^2(\Omega)} dt  + \sup\limits_{0 \le t \le T}\|y(t)\|^2_{H_0^1(\Omega)} \le c_3 \left(\|y_0\|^2_{H_0^1(\Omega)} + \|u - f(\cdot, \cdot, y)\|^2_{L^2(0, \infty; L^2(\Omega))}\right),
\end{align}
for each $T > 0$. Letting $T \to \infty$ in (\ref{Sp4}) and note that  the right hand side of (\ref{Sp4}) is independent of $T$, we get 
\begin{align}
    \label{Sp5}
    \int_0^\infty \left\|\frac{\partial y}{\partial t}\right\|^2_{L^2(\Omega)} dt  + \sup\limits_{t \ge 0}\|y(t)\|^2_{H_0^1(\Omega)} \le c_3 \left(\|y_0\|^2_{H_0^1(\Omega)} + \|u - f(\cdot, \cdot, y)\|^2_{L^2(0, \infty; L^2(\Omega))}\right), 
\end{align}
which implies that $\frac{\partial y}{\partial t} \in L^2(0, \infty; H)$ and $y \in L^\infty(0, T; V)$. 

On the other hand, we have that  for a.a. $t > 0$,  $y(\cdot, t) \in H_0^1(\Omega)$ is a unique weak solution to the following equation:
\begin{align}
    \label{Sp6}
    Ay(\cdot, t) = u(\cdot, t) - f(\cdot, t, y(\cdot, t)) - \frac{\partial y (\cdot, t)}{\partial t} \quad {\rm in} \ \Omega, \quad \quad  y(\cdot, t) = 0 \quad {\rm on} \ \partial \Omega. 
\end{align}
As proved above, the right hand side of (\ref{Sp6}) belongs to $L^2(\Omega)$ for a.a. $t > 0$. Since $a_{ij} \in C^1(\bar \Omega)$, $1 \le i, j \le N$ and $\partial \Omega$ is $C^2$, by elliptic regularity \cite[Theorem 4, p. 317]{Evan}, we have $y(\cdot, t) \in H^2(\Omega)$  for a.a. $t > 0$. Moreover, by Remark $(i)$ after \cite[Theorem 4, p. 317]{Evan}, the following estimate holds:
\begin{align}
    \label{Sp7}
    \|y(\cdot, t)\|_{H^2(\Omega)} \le c_4\left\|u(\cdot, t) - f(\cdot, t, y(\cdot, t)) - \frac{\partial y (\cdot, t)}{\partial t}\right\|_{L^2(\Omega)}, 
\end{align}
for a.a. $t > 0$  and for some $c_4 > 0$ independent of $t$. Squaring both sides of (\ref{Sp7}) and after that integrating over $(0,+\infty)$, we obtain 
\begin{align}
    \label{Sp8}
    \int_0^\infty \|y(\cdot, t)\|^2_{H^2(\Omega)} dt  \le c_5 \int_0^\infty \left\|u(\cdot, t) - f(\cdot, t, y(\cdot, t)) - \frac{\partial y (\cdot, t)}{\partial t}\right\|^2_{L^2(\Omega)} dt  < \infty, 
\end{align}
for a.a. $t > 0$  and $c_5 > 0$ independent of $t$. Here we use the facts that $u(\cdot, t), f(\cdot, t, y(\cdot, t)), \frac{\partial y (\cdot, t)}{\partial t} \in L^2(0, \infty; L^2(\Omega))$.  The estimate (\ref{Sp8}) implies that $y \in L^2(0, \infty; H^2(\Omega))$.

In summary, we have $y \in W^{1,1}_2(0, \infty; D, H) \cap L^\infty(0, \infty; V) \cap L^\infty(Q_\infty)$. Beside that, since $u \in L^2(Q_\infty) \cap L^p(0, \infty; H)$ and $f(\cdot, \cdot, y) \in L^2(Q_\infty) \cap L^\infty(Q_\infty) \subset  L^2(Q_\infty) \cap L^p(0, \infty; H)$, we have 
\begin{align}
    \label{Sp9}
    \frac{\partial y}{\partial t} +Ay  =  u - f(\cdot, \cdot, y) \in L^2(Q_\infty) \cap L^p(0, \infty; H).
\end{align}
Thus $y \in Y$. 

\noindent \textbf{Step 2.} Proving that $y$ satisfies (\ref{Sp0}) in  Definition \ref{Def.Sol}.

For this, we define for a.a. $(x, t) \in Q_\infty$,
\begin{align}
    \mathcal{A}(x, t):= \frac{\partial y}{\partial t} +Ay  + f(x, t, y) - u.
\end{align}
Then for each positive integer $n \in \mathbb N$, we have $\left.\mathcal A\right|_{Q_n} \in L^2(0, n; H)$, where $Q_n = \Omega \times (0, n)$.  Since $y$ be a weak solution to the equation \eqref{P2}-\eqref{P3} and $V = H_0^1(\Omega)$ is dense in $H = L^2(\Omega)$, we deduce that
\begin{align}
    \int_\Omega \mathcal A \eta dx = 0, \quad  \forall \eta \in H
\end{align}
and a.a. $t \in [0, n]$. 
Hence, $\mathcal A(\cdot, t)= 0$ in $H$, a.a. $t \in [0, n]$ and $y(0) = y_0$.   
This implies that for each $n \in \mathbb N$, there exists $N_n \subset [0, n]$ such that ${\rm meas}(N_n) = 0$ and 
\begin{align}
\label{Sp90}
    \mathcal A(\cdot, t) = 0 \quad {\rm in} \  H, \quad \forall  \ t \in [0, n]\setminus N_n, 
\end{align} where ${\rm meas}(N_n)$ denotes the Lebesgue measure of the set $N_n$.    
We now show that (\ref{Sp90}) is valid for a.a. $t \in (0, \infty)$. To do this, we put $\mathcal N:= \bigcup_{n=1}^{\infty} N_n$. It's easy to see that 
\begin{align}
\label{Sp10}
    {\rm meas}(\mathcal N) = {\rm meas}\Big(\bigcup_{n=1}^{\infty} N_n\Big) \le  \sum_{n=1}^{\infty} {\rm meas}(N_n) = 0.
\end{align}
Taking any $\widehat t \in (0, \infty) \setminus \mathcal N$. Then we can choose $\widehat n \in \mathbb N$ such that $\widehat t \in [0, \widehat n]$. Since $\widehat t \notin \mathcal N$, we have $\widehat t \notin N_{\widehat n}$. By replacing $n$ by $\widehat n$ in (\ref{Sp90}), we have 
\begin{align}
\label{Sp91}
    \mathcal A(\cdot, \widehat t) = 0 \quad {\rm in} \  H. 
\end{align}
Since (\ref{Sp91}) is valid for any $\widehat t \in (0, \infty) \setminus \mathcal N$ and ${\rm meas}(\mathcal N) = 0$, we have $\mathcal A(\cdot, t)= 0$ in $H$, for a.a. $t > 0$. 
Thus $y$ is (strong) solution to the equation \eqref{P2}-\eqref{P3}. 

\noindent \textbf{Step 3.} Deriving the estimate (\ref{SKeyInq1}). Indeed, it follows from (\ref{Sp1}) and (\ref{Sp2}) that 
\begin{align}
&\|y\|_{L^2(0, \infty; H_0^1(\Omega))} \le c_1 \left(\|y_0\|_{L^2(\Omega)} + \|u\|_{L^2(0, \infty; H)}\right), \label{S11.a} \\
    &\|f(\cdot, \cdot, y)\|_{L^2(0, \infty; H)} \le c_2 \|y\|_{L^2(0, \infty; H)} \le c'_2\|y\|_{L^2(0, \infty; H_0^1(\Omega))} \le c'_2c_1 \left(\|y_0\|_{L^2(\Omega)} + \|u\|_{L^2(0, \infty; H)}\right),   \label{S11.b}
\end{align} for some $c'_2 > 0$. 
From  (\ref{S11.b}) and  (\ref{Sp5}), we have 
\begin{align}
    \label{S12}
    \left\|\frac{\partial y}{\partial t}\right\|_{L^2(0, \infty; H)} &\le \sqrt{c_3}\left(\|y_0\|_{H_0^1(\Omega)} + \|u\|_{L^2(0, \infty; H)} + \|f(\cdot, \cdot, y)\|_{L^2(0, \infty; H)}\right) \nonumber\\
    &\le c_6 \left(\|u\|_{L^2(0, \infty; H)} + \|y_0\|_{L^\infty(\Omega)} +\|y_0\|_{H_0^1(\Omega)}\right), 
\end{align}
for some $c_6 > 0$. Moreover, from (\ref{Sp8}) we have 
\begin{align}
    \label{S13}
    \|y\|_{L^2(0, \infty; H^2(\Omega))} \le \sqrt{c_5} \Big(\|u\|_{L^2(0, \infty; H)} + \|f(\cdot, \cdot, y)\|_{L^2(0, \infty; H)} + \left\|\frac{\partial y}{\partial t}\right\|_{L^2(0, \infty; H)}\Big). 
\end{align}
Combining (\ref{S11.a}), (\ref{S12}) and (\ref{S13}), we get (\ref{SKeyInq1}).  This completes the proof of lemma. 
\end{proof}

\medskip

We finish this section by analyzing the following linear equation.
\begin{align}
    \label{AE}
    - \frac{\partial \varphi}{\partial t} + A \varphi + c(x, t)\varphi = u \quad {\rm in} \ Q_\infty, \quad \varphi = 0 \quad {\rm on} \ \Sigma_\infty, \quad {\rm lim}_{t \to \infty}\|\varphi(t)\|_{L^2(\Omega)} = 0, 
\end{align}  where $c: Q_\infty  \to \mathbb R$.
\begin{lemma}\label{Lemma-AE} Suppose that $(H1)$ is satisfied and there exists a constant $c_0 > 0$ such that  $0 \le c(x, t) \le c_0$ a.a. $(x, t) \in Q_\infty$. Then for each $u \in  L^2(Q_\infty) \cap L^p(0, \infty; H)$, the  equation (\ref{AE}) has a unique  solution   $\varphi\in Y$ and there exist positive constants $C_3>0$ and $C_4>0$ such that 
\begin{align}
    &\|\varphi\|_{L^\infty(Q_\infty)} \le C_3 \left(\|u\|_{L^2(Q_\infty)}  + \|u\|_{L^p(0, \infty; H)}\right), \label{KeyInq0AE} \\
     &\|\varphi\|_{W^{1,1}_2(0, \infty; D, H)} \le C_4\|u\|_{L^2(Q_\infty)}. \label{KeyInq1AE}
\end{align}
\end{lemma}
\begin{proof}
    By an analogous argument as the proof of \cite[Theorem A.4]{CasasKunisch2023} (see also \cite[Remark 5.2]{CasasKunisch2023}), for each  $u\in L^2(Q_\infty) \cap L^p(0, \infty; H)$, the equation (\ref{AE}) has a unique weak solution $\varphi \in W(0, \infty) \cap L^\infty(Q_\infty)$ and the estimate \eqref{KeyInq0AE} is fulfilled.

    We next show that $\varphi \in W^{1,1}_2(0, \infty; D, H)$. To do this, for each $T > 0$, we consider the following equation on $Q_T$:
    \begin{align}
    \label{pp1}
        - \frac{\partial z_T}{\partial t} + A z_T + c(x, t)z_T = u \quad {\rm in} \ Q_T, \quad z_T = 0 \quad {\rm on} \ \Sigma_T, \quad z_T(\cdot, T) = 0 \quad {\rm in} \ \Omega. 
    \end{align}
    By changing variable $\phi_T(t) := z_T(T - t)$, $c_T(t) := c(T - t)$ and $u_T(t) := u(T - t)$, $t \in [0, T]$, the equation (\ref{pp1}) becomes
    \begin{align}
    \label{pp2}
        \frac{\partial \phi_T}{\partial t} + A \phi_T + c_T(x, t)\phi_T = u_T \quad {\rm in} \ Q_T, \quad \phi_T = 0 \quad {\rm on} \ \Sigma_T, \quad \phi_T(\cdot, 0) = 0 \quad {\rm in} \ \Omega. 
    \end{align}
    Note that the equation (\ref{pp2}) has a unique solution $\phi_T \in W^{1,1}_2(0, T; D, H) \cap L^\infty(Q_T)$ (see \cite[Lemma 2.2]{Khanh-2024}). We also can apply Lemma \ref{Lemma-stateEq} to this equation on the infinite time horizon by extending $u_T$ by zero on $(T, \infty)$. Namely, we define 
    \begin{align}
        {\widetilde u}_T(x, t):=   \begin{cases}
            u_T(x, t)   \quad &{\rm if} \ (x, t) \in Q_T, \\
            0    &{\rm if} \ (x, t) \in Q_\infty \setminus Q_T, 
        \end{cases}  
        \quad \quad 
        {\widetilde c}_T(x, t):=   \begin{cases}
            c_T(x, t)   \quad &{\rm if} \ (x, t) \in Q_T, \\
            0    &{\rm if} \ (x, t) \in Q_\infty \setminus Q_T.
        \end{cases}
    \end{align}
    By Lemma \ref{Lemma-stateEq}, the following equation 
      \begin{align}
    \label{pp3}
        \frac{\partial \phi}{\partial t} + A \phi + \widetilde c_T(x, t)\phi = \widetilde u_T \quad {\rm in} \ Q_\infty, \quad \phi = 0 \quad {\rm on} \ \Sigma_\infty, \quad \phi(0) = 0 \quad {\rm in} \ \Omega. 
    \end{align}
    has a unique solution $\phi = \widetilde \phi_T \in Y$ and there exists $C_4 > 0$ such that 
    \begin{align}
        \label{pp4}
        \|\widetilde \phi_T\|_{W^{1,1}_2(0, \infty; D, H)} \le C_4 \|\widetilde u_T\|_{L^2(Q_\infty)}.
    \end{align}
    From this and definition of $\widetilde u_T$, we deduce that for each $T > 0$, 
    \begin{align}
        \label{pp5}
        \|\phi_T\|_{W^{1,1}_2(0, T; D, H)}  = \|\widetilde \phi_T\|_{W^{1,1}_2(0, T; D, H)} \le
        \|\widetilde \phi_T\|_{W^{1,1}_2(0, \infty; D, H)} \le C_4 \|\widetilde u_T\|_{L^2(Q_\infty)} \le C_4 \|u\|_{L^2(Q_\infty)}.
    \end{align}
    Reversing the change of variables we obtain
    \begin{align}
        \label{pp6}
        \|z_T\|_{W^{1,1}_2(0, T; D, H)} \le C_4 \|u\|_{L^2(Q_\infty)}.
    \end{align}
    We now define for each $T > 0$, 
    \begin{align}
        \label{pp7}
        \widetilde z_T(x, t) := 
        \begin{cases}
            z_T(x, t) \quad &{\rm if} \ (x, t) \in Q_T, \\
            0 &{\rm if} \ (x, t) \in Q_\infty \setminus Q_T.
        \end{cases}
    \end{align}    Then we have 
    \begin{align}
        \label{pp8}
        \|\widetilde z_T\|_{W^{1,1}_2(0, \infty; D, H)} = \|z_T\|_{W^{1,1}_2(0, T; D, H)} \le C_4 \|u\|_{L^2(Q_\infty)} < \infty.
    \end{align}
    This implies that sequence $\{\widetilde z_T\}_{T>0}$ is bounded in $W^{1,1}_2(0, \infty; D, H)$. By the reflexivity of $W^{1,1}_2(0, \infty; D, H)$, we extract a subsequence $\{T_n\}$ of positive number satisfying ${\rm lim}_{n \to \infty}T_n = \infty$ and a function $z \in W^{1,1}_2(0, \infty; D, H)$ such that $\widetilde z_{T_n} \rightharpoonup z$ in $W^{1,1}_2(0, \infty; D, H)$ as $n \to \infty$.  

    We now show that the limit function $z$ is a solution to equation (\ref{AE}). Indeed, by the weak convergence $\widetilde z_{T_n} \rightharpoonup z$ in $W^{1,1}_2(0, \infty; D, H)$ as $n \to \infty$, we have:
    \begin{align}
        \label{pp9}
        \begin{cases}
            \frac{\partial \widetilde z_{T_n}}{\partial t} \rightharpoonup \frac{\partial z}{\partial t} \quad &{\rm in} \ L^2(0, \infty, H),\\
            \widetilde z_{T_n} \rightharpoonup z \quad &{\rm in} \ L^2(0, \infty, D),\\
            A\widetilde z_{T_n} \rightharpoonup Az \quad &{\rm in} \ L^2(0, \infty, H).
        \end{cases}
    \end{align}
    Since $c \in L^\infty(Q_\infty)$ and $\widetilde z_{T_n} \rightharpoonup z \quad {\rm in} \ L^2(0, \infty, H)$, we have
    \begin{align}
        \label{pp10}
        c\widetilde z_{T_n} \rightharpoonup cz \quad {\rm in} \ L^2(0, \infty, H),
    \end{align}
Moreover, by $z_{T_n}$ is solution to (\ref{pp1}) on $Q_{T_n}$ and by definition of $\widetilde z_{T}$ in (\ref{pp7}), we have
\begin{align}
    \label{pp11}
    \int_{Q_\infty} \left(-\frac{\partial \widetilde z_{T_n}}{\partial t} + A\widetilde z_{T_n} + c(x, t)\widetilde z_{T_n}\right)\eta dxdt   =    \int_{Q_\infty} \chi_{(0, T_n)}(t) u \, \eta dxdt, \quad \forall \eta \in L^2(0, \infty; H). 
\end{align}
    Noting that $\chi_{(0, T_n)}(t) u \to u$ strongly in $L^2(Q_\infty)$ as $n \to \infty$, we can pass to the limit as $n \to \infty$ in \eqref{pp11} using the weak convergences \eqref{pp9}-\eqref{pp10} to obtain
    \begin{align}
        \label{pp12}
        \int_{Q_\infty} \left( -\frac{\partial z}{\partial t} + Az + c(x, t)z - u \right) \eta \, dx dt = 0, \quad \forall \eta \in L^2(0, \infty; H).
    \end{align}
    Since \eqref{pp12} holds for all $\eta \in L^2(0, \infty; H)$, it follows that $z$ satisfies equation \eqref{AE} a.e. in $Q_\infty$.  By the uniqueness of weak solution to \eqref{AE}, we conclude that $z = \varphi$. Consequently, $\varphi \in W^{1,1}_2(0, \infty; D, H) \cap L^\infty(Q_\infty)$, and so $\varphi \in Y$. 

    Finally, by the lower semicontinuity of the norm with respect to weak convergence in $W^{1,1}_2(0, \infty; D, H)$, we get
    \begin{align}
        \label{pp13}
        \|\varphi\|_{W^{1,1}_2(0, \infty; D, H)} \le \liminf_{n \to \infty} \|\widetilde z_{T_n}\|_{W^{1,1}_2(0, \infty; D, H)} \le C_4 \|u\|_{L^2(Q_\infty)},
    \end{align}
    which completes the proof of \eqref{KeyInq1AE} and the lemma.  
\end{proof}


\section{KKT optimality conditions and regularity of multipliers}

\subsection{Mathematical programming problem}

Firstly, we recall some notations and facts of variational analysis and derive necessary optimality conditions for a mathematical programming problem
which will be used in the next section.  

Let $E, W$  and $Z$ be  Banach spaces with the dual spaces $E^*$, $W^*$ and  $Z^*$, respectively. Let $M$ be a nonempty and closed subset in $Z$ and $\bar z\in M$. The set
\begin{align}
T(M, \bar z):&=\left\{h\in Z\;|\; \exists t_n\to 0^+, \exists h_n\to h, \bar z+t_nh_n\in M \ \ \forall n\in\mathbb{N}\right\},
\end{align}
is called  {\em the contingent cone} to $M$ at $\bar z$. The set 
\begin{align}
N(M, \bar z):=\{z^*\in Z^*| \langle z^*, z\rangle\leq 0\quad\forall z\in T(M, \bar z)\}, 
\end{align} is called {\em the normal cone} to $M$ at $\bar z$.  It is well-known that if $M$ is convex then
\begin{align}
T (M, \bar z)=\overline{\rm cone}(M-\bar z), \quad N(M, \bar z)=\{z^*| \langle z^*, z-\bar z\rangle \leq 0\quad \forall z\in M\},
\end{align} 
where ${\rm cone }(M-\bar z):=\{\lambda (h-\bar z)\;|\; h\in M, \lambda>0\}$.

Let $\psi: Z \to {\mathbb R}$; $F: Z \to W$ and $G: Z \to E$ be given mappings and $K$ be a nonempty closed convex subset in $E$. Consider the following  optimization problem:
\begin{align}
\psi(z) \to \inf,    \quad {\rm subject \ to} \  \    F(z) = 0,  \  G(z) \in K.    \label{mP1}
\end{align}  Given a feasible point $z_0$ of  \eqref{mP1}, we impose the following assumptions.

\noindent $(A1)$ The mappings $\psi, F$ and $G$ are of class $C^2$ around $z_0$.

By defining $K_1=\{0\}\times K$ and $G_1=(F, G)$. Then the constraints $F(z) = 0$ and $G(z) \in K$ are equivalent to the constraint:
$G_1(z) \in K_1$.
\begin{definition}
    A feasible point  $z_0$ is said to satisfy the Robinson constraint qualification  if
\begin{align}\label{RobinsonCond1}
0\in {\rm int} \{G_1(z_0) + DG_1(z_0)Z -K_1\}. 
\end{align}
\end{definition}
 By Proposition 2.95 in \cite{Bonnans-2000}, condition \eqref{RobinsonCond1} is equivalent to $DG_1(z_0)Z -{\rm cone}(K_1-G_1(z_0))=W\times E$.
 This means that for any $(w, e)\in W\times E$, there exists $z\in Z$ and $v\in {\rm cone}(K-G(z_0))$ such that 
\begin{equation}
\label{RobinsonCond3}
\begin{cases}
DF(z_0)z=w,\\
DG(z_0)z-v=e.
\end{cases}
\end{equation}  The Robinson constraint qualification guarantees that the necessary optimality conditions are of KKT type. In this section we need this condition. 

\noindent $(A2)$ $z_0$ satisfies the Robinson constraint qualification \eqref{RobinsonCond3}.

\medskip

Let $\mathcal L : Z \times W^* \times E^* \to \mathbb R$, ${\mathcal L}\left( {z,{w^*},{e^*}} \right): = \psi(z) + \langle w^*, F(z)\rangle +\langle e^*, G(z)\rangle$, be the Lagrange function  associated with the problem \eqref{mP1}. We say that $w^*$ and $e^*$ are Lagrange multipliers at $z_0$ if the following conditions are fulfilled:
\begin{align}
&D_z {\mathcal L}\left( {z_0,{w^*},{e^*}} \right)= D\psi(z_0) + DF(z_0)^*w^* + DG(z_0)^* e^*=0,\\
& e^*\in N(K, G(z_0)). 
\end{align} 
Denote by $\Lambda[z_0]$ the set of Lagrange multipliers at $z_0$, and by ${\mathcal C}_0[z_0]$  the set of vectors $d \in Z$ satisfying:
\begin{align}
    D\psi(z_0)d \leq 0, \quad DF(z_0)d = 0 \quad {\rm and} \quad DG(z_0)d  \in {\rm cone}(K-G(z_0)).
\end{align}

We have the following result on  first and second-order necessary optimality conditions. 

\begin{lemma}\label{Lemma-Optim} Suppose that $(A1)$ and $(A2)$ are satisfied, and $z_0$ is a locally optimal solution. Then $\Lambda[z_0]$ is nonempty and 
\begin{align}\label{NonnegativeSOC}
\sup_{(w^*, e^*)\in\Lambda[z_0]}\big(D^2\psi(z_0) d^2 + w^* D^2F(z_0)d^2 + e^*D^2G(z_0)d^2\big)\geq 0, \quad\forall d\in{\mathcal C}_0[z_0]. 
\end{align} 
\end{lemma}
\begin{proof} By \cite[Theorem 3.9]{Bonnans-2000}, the set $\Lambda[z_0]$ is nonempty and weakly star compact. By \cite[Theorem 3.45]{Bonnans-2000}, \eqref{NonnegativeSOC} is valid for all $d\in \mathcal{C}_0[z_0]$. The lemma is proved.
\end{proof}


\subsection{First- and second-order necessary optimality conditions}

In this section, we establish necessary optimality conditions for the problem (\ref{P1})-(\ref{P4}) and study the regularity of the associated Lagrange multipliers.

Let us denote by $\Phi$ the feasible set of the problem \eqref{P1}-\eqref{P4}, that is, $\Phi$ consists of  all couples $(y, u)$ in $\left(W^{1,1}_2(0, \infty; D, H) \cap L^\infty(Q_\infty)\right) \times \left(L^2(Q_\infty) \cap L^\infty(Q_\infty)\right)$ such that (\ref{P2})-(\ref{P4}) are satisfied.

Let $\phi: \Omega\times[0, \infty) \times\mathbb{R}\times\mathbb{R}\to\mathbb{R}$ be a mapping which stands for $L$ and $g$. We impose the following hypotheses. 

\noindent $(H3)$ $(i)$ $\phi$ is a Carath\'{e}odory  function and  for each $(x,t)\in \Omega\times [0, \infty)$, $\phi(x, t, \cdot, \cdot)$ is of class $C^2$ and satisfies the following property:  for each $M>0$, there exists $k_{\phi,M}>0$ such that 
\begin{align}
    &|\phi(x, t, y_1, u_1)-\phi(x, t, y_2, u_2)|+|\phi_y(x, t, y_1, u_1)-\phi_y(x, t, y_2, u_2)|  \nonumber \\
    &+|\phi_u(x, t, y_1, u_1)-\phi_u(x, t, y_2, u_2)|+|\phi_{yy}(x, t, y_1, u_1)-\phi_{yy}(x, t, y_2, u_2)|  \nonumber \\
    &+|\phi_{yu}(x, t, y_1, u_1)-\phi_{yu}(x, t, y_2, u_2)|+ |\phi_{uu}(x, t, y_1, u_1)-\phi_{uu}(x, t, y_2, u_2)| \nonumber \\
    &\le k_{\phi,M}(|y_1-y_2|+ |u_1-u_2|), 
\end{align}  for all $(x, t, y_i, u_i)\in \Omega\times[0, \infty)\times \mathbb{R}\times\mathbb{R}$ satisfying $|y_i|, |u_i|\leq M$ with $i=1,2$. 

$(ii)$ For the function $L$, we further assume that $L(\cdot, \cdot, 0, 0) \in L^1(Q_\infty)$, $L_y(\cdot, \cdot, 0, 0) \in L^2(Q_\infty) \cap L^\infty(Q_\infty)$, $L_u(\cdot, \cdot, 0, 0) \in L^2(Q_\infty) \cap L^\infty(Q_\infty)$ and for each $M > 0$, there exists $k_{L, M} > 0$ such that
\begin{align}
    |L_{yy}(x, t, y, u)| +  |L_{yu}(x, t, y, u)| + |L_{uu}(x, t, y, u)|  \le k_{L, M}, 
\end{align}
for a.a. $(x, t) \in Q_\infty$ and for all $y, u \in \mathbb R$ satisfying $|y|, |u| \le M$.

$(iii)$ For the function $g$, we further assume that $g(\cdot, \cdot, 0, 0) \in L^2(Q_\infty) \cap L^\infty(Q_\infty)$ and for each $M > 0$, there exists $k_{g, M} > 0$ such that
\begin{align}
    |g_{y}(x, t, y, u)| +  |g_{u}(x, t, y, u)| + |g_{yy}(x, t, y, u)| +  |g_{yu}(x, t, y, u)| + |g_{uu}(x, t, y, u)|  \le k_{g, M}, 
\end{align}
for a.a. $(x, t) \in Q_\infty$ and for all $y, u \in \mathbb R$ satisfying $|y|, |u| \le M$.

Let $\bar z = (\bar y, \bar u) \in \Phi$. In the sequel, symbols $\phi[x,t]$, $\phi_y[x,t]$, $\phi_u[\cdot,\cdot]$, etc.,
stand for $\phi(x,t,\bar y(x,t),\bar u(x,t))$,
$\phi_y(x,t,\bar y(x,t),\bar u(x,t))$,
$\phi_u(\cdot,\cdot,\bar y(\cdot),\bar u(\cdot))$, etc, respectively.

\noindent $(H4)$ The function $\dfrac{1}{g_u[\cdot, \cdot]}$ belongs to $L^\infty (Q_\infty)$, and $f_y[x, t] + \dfrac{g_y[x, t]}{g_u[x, t]} \ge 0$ a.a. $(x, t) \in Q_\infty$.

Note that hypothesis $(H3)$ makes sure that $J$ and $g$ are of class $C^2$ on $Y\times U$. Meanwhile, $(H4)$ guarantees that the Robinson constraint qualification is satisfied and the Lagrange multipliers belong to $L^2(Q_\infty) \cap L^\infty (Q_\infty)$.  For example, it is straightforward to verify that the following pairs of functions satisfy assumptions $(H2)$-$(H4)$:
\begin{align*}
    &f(x,t,y)=y^3+ 2y \ \  {\rm and} \ \ g(x,t,y,u)= -y+ \frac{1}{2}u, \\
    &f(x,t,y)=y^3+ y \ \  {\rm and} \ \ g(x,t,y,u)= \ln(1 + y^2) +  u, \\
    &f(x,t,y)= 3y \ \  {\rm and} \ \ g(x,t,y,u)= \sin(y)+ u^3 + \frac{1}{2}u.
\end{align*}

Let ${\mathcal C}_0[\bar z]$ be a set of all $z = (y, u) \in Y\times U$ such that the following conditions hold: 
\begin{itemize}
\item [$(c_1)$] $\displaystyle \int_{Q_\infty} (L_y[x, t]y(x, t) + L_u[x, t]u(x, t))dxdt  \le 0$, 

\item [$(c_2)$] $\dfrac{\partial y}{\partial t} + Ay + f_y[x, t]y = u, \quad y(0) = 0$, 

\item[$(c_3)$] $g_y[\cdot, \cdot]y + g_u[\cdot, \cdot]u \in {\rm cone}(K_\infty - g[\cdot, \cdot])$,  
\end{itemize} where
\begin{align}
\label{KVC}
    K_\infty := \{v \in L^2(Q_\infty) \cap L^\infty(Q_\infty): a \le v(x, t) \le b  \quad a.a. \ (x, t) \in Q_\infty\}.
\end{align}  
Define ${\mathcal C}[\bar z] :=  \overline {{\mathcal C}_0 [\bar z]}$, which is the closure of ${\mathcal C}_0[\bar z]$ in $W^{1,1}_2(0, \infty; D, H) \times L^2(Q_\infty)$. The set ${\mathcal C}[\bar z]$ is called a critical cone to the problem \eqref{P1}-\eqref{P4} at $\bar z$. Each vector $(y, u)\in {\mathcal C}[\bar z]$ is called a critical direction.

\begin{theorem}\label{Theorem 1}  Suppose that assumptions $(H1)$-$(H4)$ are satisfied and $\bar z = (\bar y, \bar u) \in \Phi$ is a locally optimal solution of the problem \eqref{P1}-\eqref{P4}.  Then  there exist a function $\varphi \in W^{1,1}_2(0, \infty; D, H) \cap L^\infty(Q_\infty)$  and a function $e \in L^2(Q_\infty) \cap L^\infty(Q_\infty)$ such that the following conditions are fulfilled:

\noindent $(i)$ (the adjoint equation) 
\begin{align}
    \begin{cases}
        - \dfrac{\partial \varphi}{\partial t} + A^* \varphi + f_y[\cdot, \cdot]\varphi = -L_y[\cdot, \cdot]-e g_y[\cdot, \cdot] \quad {\rm in} \ Q_\infty, \\
        \varphi = 0 \quad {\rm on} \ \Sigma_\infty,  \quad
        \lim_{T \to \infty} \|\varphi(T)\|_{L^2(\Omega)} = 0,
    \end{cases}
\end{align}
where $A^*$ is the adjoint operator of $A$, which is defined by $A^*\varphi :=  - \sum_{i,j = 1}^N D_i\left(a_{ij}\left( x \right) D_j \varphi \right)$;

 \noindent $(ii)$ (the stationary condition in $u$) 
\begin{align}
    L_u[x, t] - \varphi(x,t) + e(x,t)g_u[x, t] = 0 \ \ {\rm a.a.} \  (x, t) \in Q_\infty;
\end{align}

\noindent $(iii)$ (the complementary condition) 
\begin{align}\label{ComlementCond}
e(x,t) \in N([a, b], g[x, t])     \quad {\rm a.a.} \ (x,t)\in Q_\infty;
\end{align}

\noindent $(iv)$ (the nonnegative second-order condition)
    \begin{align}\label{SOC1}
        &D_{(y, u)}^2\mathcal{L}(\bar y, \bar u, \varphi, e)[(y, u), (y, u)] := \int_{Q_\infty} \left(L_{yy}[x, t]y^2 + 2L_{yu}[x, t]yu + L_{uu}u^2 \right)dxdt  \nonumber \\ +  
        &\int_{Q_\infty} e\left(g_{yy}[x, t]y^2 + 2g_{yu}[x, t]yu + g_{uu}u^2 \right)dxdt
        + \int_{Q_\infty} \varphi f_{yy}[x, t]y^2dxdt \ge 0,  \  \forall (y, u) \in \mathcal C[(\bar y, \bar u)]. 
    \end{align}  
\end{theorem}
\begin{proof}  With the spaces $Y$ and $U$ defined in Section 2, we introduce the following Banach spaces:
\begin{align*}
    Z := Y \times U, \quad W := W_1 \times W_2, \quad E := U = L^2(Q_\infty) \cap L^\infty(Q_\infty), \\
    W_1 := L^2(Q_\infty) \cap  L^p(0, \infty; H), \quad W_2 := H_0^1(\Omega) \cap L^\infty(\Omega).
\end{align*}
Define mappings $F: Z \to W$ and  $G: Z \to E$ by setting
\begin{align}
     &F(y, u) = \left(F_1(y, u),   F_2(y, u)\right) = \left(\frac{\partial y}{\partial t} + Ay + f(\cdot, \cdot, y) - u, \    y(0) - y_0 \right),  \\
     &G(y, u) = g(\cdot, \cdot, y,  u).
\end{align} 
By definition of space $Y$, if $(y, u) \in Y\times U$ then $\frac{\partial y}{\partial t} + Ay \in W_1$, and also $f(\cdot, \cdot, y), u \in L^2(Q_\infty) \cap L^\infty(Q_\infty) \subset L^2(Q_\infty) \cap  L^p(0, \infty; H) = W_1$. Hence  $\frac{\partial y}{\partial t} + Ay + f(\cdot, \cdot, y) - u \in  W_1$,  and so $F_1$ is well defined. On the other hand,  for any $T > 0$, we have $\left.y\right|_{Q_T} \in W^{1,1}_2(0, T; D, H) \hookrightarrow  C([0, T], V)$. Hence, $y(0) \in H_0^1(\Omega)$. Since $y\in L^\infty(Q_\infty)$, there exists a constant $M>0$ such that $|y(x, t)|\le M$ for a.a. $(x, t)\in Q_\infty$. Particularly, we can choose $t_n\in (0, \frac{T}{n}]$, $n = 1, 2, \cdots$ such that 
$|y(x, t_n)|\le M$ for all $n$ and a.a. $x\in\Omega$ and 
$$
y(\cdot, 0)=\lim_{n\to\infty} y(\cdot, t_n)\quad \text{in} \ V.
$$ This implies that $\|y(\cdot, 0)-y(\cdot, t_n)\|_{L^2(\Omega)}\to 0$ as $n\to \infty$. By passing to a subsequence, we may assume that $y(x, t_n)\to y(x, 0)$ for a.a. $x\in\Omega$. It follows that 
\begin{align}
 |y(x, 0)|\le |y(x, 0)-y(x, t_n)| + |y(x, t_n)|\le |y(x, 0)-y(x, t_n)| + M.
\end{align} By passing to the limit when $n\to \infty$, we get $|y(x, 0)|\le M$. Hence $y(\cdot, 0)\in L^\infty(\Omega)$. Consequently, $y\in H_0^1(\Omega)\cap L^\infty(\Omega)$. Thus  $F_2$ is well defined and so is $F$. By  $(H3)$-$(iii)$,  $G$ is well defined. 

We now reformulate the problem \eqref{P1}-\eqref{P4} as follows:
\begin{align}
\label{baitoanmin}
    J(y,u) \to {\rm min},     \quad {\rm subject \ to} \  \   F(y,u) = 0,  \   G(y,u) \in K_\infty,  
\end{align} where the set $K_\infty$ is defined as in (\ref{KVC}). We then apply Lemma \ref{Lemma-Optim} to the problem (\ref{baitoanmin}) to derive necessary optimality conditions.
    
\noindent \textbf{Step 1.} \textit{Verification of assumptions $(A1)$ and $(A2)$.} 

\noindent $\bullet$ Verification of $(A1)$. From $(H2)$ and $(H3)$ we see that the mappings $J, F$ and $G$ are of class $C^2$ around $\bar z  = (\bar y, \bar u)$. Hence, $(A1)$ is valid. Here $D_{(y, u)}J(\bar z),  D_{(y, u)}^2J(\bar z), D_{(y, u)}F(\bar z),  D_{(y, u)}^2F(\bar z)$,  $D_{(y, u)}G(\bar z)$ and $D_{(y, u)}^2G(\bar z)$ are defined as follows: 
\begin{align}   
    &D_{(y, u)}J(\bar z)(y, u) = \int_{Q_\infty}\left(L_y[x, t]y + L_u[x, t]u\right)dxdt, \\
    &D_{(y, u)}^2J(\bar z)(y, u)^2 = \int_{Q_\infty}\left(L_{yy}[x, t]y^2 + 2L_{yu}[x, t]yu + L_{uu}[x, t]u^2\right)dxdt, \label{A1.1} \\
    &D_{(y, u)}F(\bar z)(y, u) = \left(D_{(y, u)}F_1(\bar z)(y, u), \ D_{(y, u)}F_2(\bar z)(y, u)\right) \\
    & \quad {\rm where} \  D_{(y, u)}F_1(\bar z)(y, u) = \dfrac{\partial y}{\partial t} + Ay + f_y[\cdot, \cdot]y - u, \quad D_{(y, u)}F_2(\bar z)(y, u) = y(0), \\
    &D_{(y, u)}^2F(\bar z)(y, u)^2 = \left(D_{(y, u)}^2F_1(\bar z)(y, u)^2, \  D_{(y, u)}^2F_2(\bar z)(y, u)^2\right) \label{A1.2} \\
    & \quad {\rm where} \  D_{(y, u)}^2F_1(\bar z)(y, u)^2 = f_{yy}[\cdot, \cdot]y^2,  \quad D_{(y, u)}^2F_2(\bar z)(y, u)^2 = 0,\\
    &D_{(y, u)}G(\bar z)(y, u) = g_y[x, t]y + g_u[x, t]u, \\
    &D_{(y, u)}^2G(\bar z)(y, u)^2 = g_{yy}[x, t]y^2 + 2g_{yu}[x, t]yu + g_{uu}[x, t]u^2,  \label{A1.3}
\end{align}
for all $(y, u) \in Z$.

\noindent $\bullet$ Verification of $(A2)$. For this we show that the Robinson constraint qualification \eqref{RobinsonCond3} is valid.  Take any $(\hat u, \hat y_0)\in W$ and $e\in E$, we want to show that there exist $(y, u)\in Y\times U$ and $v\in {\rm cone}(K_\infty-g[\cdot, \cdot])$ such that
\begin{align}\label{RobinEq0}
\begin{cases}
\dfrac{\partial y}{\partial t} + Ay + f_y[\cdot, \cdot] y - u= \hat u, \quad  y(0)=\hat y_0,\\
g_y[x,t] y + g_u[x,t]u - v= e.
\end{cases}
\end{align} Indeed, we choose $v=0 \in {\rm cone}(K_\infty-g[\cdot, \cdot])$ and consider the equation
\begin{align}
\label{RBS1}
    \dfrac{\partial y}{\partial t} + Ay + \left(f_y[\cdot, \cdot] + \dfrac{g_y[\cdot, \cdot]}{g_u[\cdot, \cdot]} \right)y  = \hat u + \frac{e}{g_u[\cdot, \cdot]}, \quad  y(0)=\hat y_0.
\end{align}
By $(H4)$, we have $f_y[x, t] + \frac{g_y[x, t]}{g_u[x, t]} \ge 0$ a.a. $(x, t) \in Q_\infty$. Also, $\hat u \in W_1 = L^2(Q_\infty) \cap  L^p(0, \infty; H)$, $\frac{1}{g_u[\cdot, \cdot]} \in L^\infty(Q_\infty)$ and $e \in E = L^2(Q_\infty) \cap L^\infty(Q_\infty) \subset L^2(Q_\infty) \cap  L^p(0, \infty; H)$ for $p > \frac{4}{4 - N}$. Hence, the right hand side of (\ref{RBS1}) belongs to $L^2(Q_\infty) \cap  L^p(0, \infty; H)$. Combining this with $\hat y_0 \in W_2 = H_0^1(\Omega) \cap L^\infty(\Omega)$, by Lemma \ref{Lemma-stateEq}, the equation (\ref{RBS1}) has a unique solution $y \in Y$. 
We now define 
 \begin{align}
     u := \dfrac{e-g_y[\cdot, \cdot]y}{ g_u[\cdot, \cdot]}.
 \end{align}
 Then  we have $(y, u) \in Y \times U$ and $(y, u)$ satisfies (\ref{RobinEq0}) with $v = 0$.  
Therefore, the Robinson constraint qualification is valid. 

\noindent \textbf{Step 2.} \textit{Deriving optimality conditions.} In this case the Lagrange function which is associated with the problem is defined as follows:
\begin{align}
    &\mathcal{L}: Y \times U \times W_1^* \times W_2^* \times E^* \to  \mathbb R, \nonumber  \\
    &\mathcal{L}(y, u, \phi_1^*, \phi_2^*, e^*) = \int_{Q_\infty} L(x, t, y, u)dxdt  \nonumber \\ 
    &+ \left\langle \phi_1^*, \frac{\partial y}{\partial t} + Ay + f(\cdot, \cdot, y) -u  \right\rangle_{W_1^*, W_1} + \left\langle \phi_2^*, y(0) - y_0 \right\rangle_{W_2^*, W_2} + \left\langle e^*, g(\cdot, \cdot, y, u)\right\rangle_{E^*, E}.
\end{align}
As it was shown in Step 1, all assumptions of Lemma \ref{Lemma-Optim} are fulfilled. Therefore,  there exist multipliers  
\begin{align}
    &\phi_1^* \in W_1^* = \left(L^2(Q_\infty) \cap  L^p(0, \infty; H)\right)^*, \\
    &\phi_2^* \in W_2^* = \left(H_0^1(\Omega) \cap L^\infty(\Omega)\right)^*, \\
    &e^* \in  E^* = \left(L^2(Q_\infty) \cap  L^\infty(Q_\infty)\right)^*, 
\end{align}
such that the following conditions hold:
\begin{align}
    &e^* \in N(K_\infty, g[\cdot, \cdot]),  \label{dk1} \\
    &D_{(y, u)}{\mathcal L}(\bar z, \phi_1^*, \phi_2^*, e^*) = 0,   \label{dk2}\\
    &\sup_{(\phi_1^*, \phi_2^*, e^*)\in\Lambda[\bar z]}D^2_{(y, u)}{\mathcal L}(\bar z, \phi_1^*, \phi_2^*, e^*)[d, d] \ge 0, \quad\forall d = (y, u) \in{\mathcal C}_0[\bar z].  \label{dk3}
    \end{align}
The condition (\ref{dk2}) is equivalent to the two following relations: 
\begin{align}
    &\int_{Q_\infty}L_y[x, t]ydxdt    +    \left\langle \phi_1^*, \frac{\partial y}{\partial t} + Ay + f_y[\cdot, \cdot]y \right\rangle_{W_1^*, W_1}    
    \nonumber \\  
    &\hspace{2.75cm} + \left\langle \phi_2^*, y(0) \right\rangle_{W_2^*, W_2} + \left\langle e^*, g_y[\cdot, \cdot]y\right\rangle_{E^*, E} = 0, \quad \forall y \in Y, \label{dk2.1} \\
    &\int_{Q_\infty} L_u[x, t]udxdt -  \left\langle \phi_1^*, u\right\rangle_{W_1^*, W_1} + \left\langle e^*, g_u[\cdot, \cdot]u\right\rangle_{E^*, E} = 0, \quad \forall u \in U.  \label{dk2.2}
\end{align} 
With each $y \in Y$, we consider $u: = \frac{g_y[\cdot, \cdot]}{g_u[\cdot, \cdot]}y$. By $(H3)$-$(iii)$ and $(H4)$, $\frac{g_y[\cdot, \cdot]}{g_u[\cdot, \cdot]} \in L^\infty(Q_\infty)$. Combining this with $y \in Y \subset U$, we get $u \in U$. Then, we have
\begin{align}
    &\left\langle e^*, g_u[\cdot, \cdot]u\right\rangle_{E^*, E} = \left\langle e^*, g_u[\cdot, \cdot]\frac{g_y[\cdot, \cdot]}{g_u[\cdot, \cdot]}y\right\rangle_{E^*, E} = \left\langle e^*, g_y[\cdot, \cdot]y\right\rangle_{E^*, E},
\end{align}
and insert  $u = \frac{g_y[\cdot, \cdot]}{g_u[\cdot, \cdot]}y$ into (\ref{dk2.2}), we obtain 
\begin{align}
\label{dk2.bb1}
    \left\langle e^*, g_y[\cdot, \cdot]y\right\rangle_{E^*, E} = - \int_{Q_\infty} L_u[x, t]\frac{g_y[x, t]}{g_u[x, t]}ydxdt +  \left\langle \phi_1^*, \frac{g_y[\cdot, \cdot]}{g_u[\cdot, \cdot]}y\right\rangle_{W_1^*, W_1}.
\end{align}
Combining  (\ref{dk2.1}) with (\ref{dk2.bb1}), we get
\begin{align}
\label{dk2.1-MODIFY}
\left \langle \phi_1^*, \frac{\partial y}{\partial t}  + Ay  + h(\cdot, \cdot, y)  \right\rangle_{W_1^*, W_1}  + \left\langle \phi_2^*, y(0) \right\rangle_{W_2^*, W_2}  
&= \int_{Q_\infty}\left(-L_y[x, t] + \frac{g_y[x, t]}{g_u[x, t]}L_u[x, t]\right)ydxdt,  
\end{align} for all $y \in Y$,  
 where the function $h: \Omega \times [0, \infty)\times\mathbb R \to \mathbb R$ is defined by setting 
\begin{align}
\label{h-function}
h(x, t, y) :=\left(f_y[x, t] +\frac{g_y[x, t]}{g_u[x, t]}\right)y. 
\end{align}
We now consider the following equation:
\begin{align}
    -&\frac{\partial \varphi}{\partial t}  + A^* \varphi + h(x, t, \varphi)  = -L_y[x, t] + \frac{g_y[x, t]}{g_u[x, t]}L_u[x, t] \quad {\rm in} \ Q_\infty,  \label{Eq.Varphi.1} \\
    &\varphi = 0 \quad {\rm on} \ \Sigma_\infty,    \quad  \lim_{T \to \infty} \|\varphi(T)\|_{L^2(\Omega)} = 0,       \label{Eq.Varphi.111}
\end{align}
where the function $h$ is  defined by \eqref{h-function}. By $(H2)$, $(H3)$ and $(H4)$, we have $0 \le f_y[\cdot, \cdot] +\frac{g_y[\cdot, \cdot]}{g_u[\cdot, \cdot]} \in L^\infty(Q_\infty)$. Also, $-L_y[\cdot, \cdot] + \frac{g_y[\cdot, \cdot]}{g_u[\cdot, \cdot]}L_u[x, t] \in L^2(Q_\infty) \cap L^\infty(Q_\infty) \subseteq L^p(0, \infty, L^2(\Omega))$, for $p > \frac{4}{4 - N}$. By Lemma \ref{Lemma-AE}, the equation (\ref{Eq.Varphi.1})-(\ref{Eq.Varphi.111}) has a unique solution $\varphi \in W^{1,1}_2(0, \infty; D, H) \cap L^\infty(Q_\infty)$. 
Multiplying both sides of equation (\ref{Eq.Varphi.1}) by $y \in Y$ and integrating on $Q_\infty$,  we obtain
\begin{align}
    \label{Eq.Varphi.3}
    \int_{Q_\infty} \left(- \frac{\partial \varphi}{\partial t}  + A^* \varphi + h(x, t, \varphi)\right)y dxdt = \int_{Q_\infty}\left(-L_y[x, t] + \frac{g_y[x, t]}{g_u[x, t]}L_u[x, t]\right)y dxdt,  \quad \forall y \in Y. 
\end{align}
Note that 
\begin{align}
    &\int_{Q_\infty} h(x, t, \varphi)y dxdt = \int_{Q_\infty} h(x, t, y) \varphi dxdt,  \label{Eq.Varphi.31} \\
    &\int_{Q_\infty} (A^*\varphi) ydxdt = \int_0^\infty \left \langle A^* \varphi, y(t) \right \rangle_{H, H} dt = \int_0^\infty \left \langle Ay, \varphi \right \rangle_{H, H} dt = \int_{Q_\infty} (Ay) \varphi dxdt.    \label{Eq.Varphi.32} 
\end{align}
By the condition (\ref{Eq.Varphi.111}) and the boundedness of $y$ in $L^\infty(Q_\infty)$, 
\begin{align}
    \left|\int_\Omega \varphi(T) y(T) dx\right| \le \|\varphi(T)\|_{L^2(\Omega)} \|y(T)\|_{L^2(\Omega)} \le {\rm meas}(\Omega)^{\frac{1}{2}}\|y\|_{L^\infty(Q_\infty)}\|\varphi(T)\|_{L^2(\Omega)} \to 0, 
\end{align} as $T \to \infty$. From this, integrating by parts, we obtain
\begin{align}
\label{Eq.Varphi.33}
    - \int_{Q_\infty} \frac{\partial \varphi}{\partial t} y dxdt = - \int_0^\infty \left \langle \frac{\partial \varphi}{\partial t},  y \right \rangle_{H, H} dt = \int_\Omega \varphi (0)y(0) dx + \int_{Q_\infty} \frac{\partial y}{\partial t} \varphi dxdt.
\end{align}
It follows from (\ref{Eq.Varphi.3}), (\ref{Eq.Varphi.31}), (\ref{Eq.Varphi.32}) and (\ref{Eq.Varphi.33}) that
\begin{align}
    \label{Eq.Varphi.4}
    \int_{Q_\infty}\left(\frac{\partial y}{\partial t}  + Ay  + h(x, t, y)\right)\varphi dxdt + \int_\Omega \varphi (0)y(0) dx 
    = \int_{Q_\infty}\left(-L_y[x, t] + \frac{g_y[x, t]}{g_u[x, t]}L_u[x, t]\right)ydxdt,  
\end{align}  for all $y \in Y$.   
Subtracting (\ref{dk2.1-MODIFY}) from (\ref{Eq.Varphi.4}), we get 
\begin{align}
\label{Eq.Varphi.5}
    &\int_{Q_\infty}\varphi  \left(\frac{\partial y}{\partial t}  + Ay  + h(x, t, y)\right) dxdt  - \left\langle\phi_1^*, \frac{\partial y}{\partial t}  + Ay  + h(\cdot, \cdot, y)\right\rangle_{W_1^*, W_1}  \nonumber \\ 
    &+ \int_\Omega \varphi (0)y(0) dx  - \left\langle \phi_2^*, y(0) \right\rangle_{W_2^*, W_2} = 0,  \quad \forall y \in Y. 
\end{align} 
On the other hand, as it was shown that for every $\vartheta \in W_1 =  L^2(Q_\infty) \cap L^p(0, \infty; H)$ and for every $\psi \in W_2=   H_0^1(\Omega) \cap L^\infty(\Omega)$, the following parabolic equation:
\begin{align}
    \frac{\partial y}{\partial t}  + Ay  + h(x, t, y)  = \vartheta,  \quad y(0) = \psi, 
\end{align}
has a unique solution $y \in Y$. From this and \eqref{Eq.Varphi.5}, we deduce that 
\begin{align*}
    &\left \langle \phi_1^*, \vartheta  \right\rangle_{W_1^*, W_1}  = \int_{Q_\infty}\varphi \vartheta dxdt, \quad \forall \vartheta \in L^2(Q_\infty) \cap L^p(0, \infty; H), \\
    &\left\langle \phi_2^*, \psi \right\rangle_{W_2^*, W_2} = \int_\Omega \varphi (0)\psi dx, \quad \forall \psi \in H_0^1(\Omega) \cap L^\infty(\Omega). 
\end{align*}
It follow that 
\begin{align}
    \phi_1^*  =  \varphi \quad  {\rm in} \ Q_\infty, \quad   \phi_2^*=\varphi (0) \quad   {\rm in}\ \Omega.
\end{align}
So, from \eqref{dk2.2}, we have 
\begin{align}\label{dk2.2b}
    \int_{Q_\infty} L_u[x, t]udxdt - \int_{Q_\infty} \varphi u dxdt  + \left\langle g_u[x, t] e^*, u\right\rangle_{E^*, E} = 0, \quad \forall u \in U.
\end{align} 
Hence we can identify $e^*$ with a function $e$ as follows:
\begin{align}
 \label{Eq.e.1}
    e := \frac{\varphi - L_u[\cdot, \cdot]}{g_u[\cdot, \cdot]}  \in L^2(Q_\infty) \cap L^\infty(Q_\infty), 
\end{align}
and 
\begin{align}
    L_u[x, t]   -  \varphi(x, t) + g_u[x, t] e(x, t) =  0 \quad {\rm a.a.} \ (x, t) \in Q_\infty,  
\end{align} 
which is the assertion $(ii)$ of the theorem.  
By \eqref{dk1} and \cite[Corollary 4]{Pales}, we have $e(x,t)\in N([a, b]; g[x,t])$ for a.a. $(x, t)\in {Q_\infty}$. We obtain the assertion $(iii)$ of the theorem. 
   Inserting \eqref{Eq.e.1} into  equation \eqref{Eq.Varphi.1}, we obtain the assertion $(i)$ of the theorem.

Note that the Lagrange function now becomes
\begin{align}
\label{LagrangeFunction2}
&\mathcal{L}(y, u, \varphi, e)  \nonumber \\
&=J(y, u) +\int_{Q_\infty} \left[y\left(-\frac{\partial \varphi}{\partial t} +A^*\varphi\right) + \left(f(x, t, y) - u\right)\varphi + eg(x,t, y, u)\right]dxdt  -  \int_\Omega \varphi(0) y_0 dx.   
\end{align}
Let us show that  $(\varphi, e)$ is unique. Indeed, assume that there are two couples $(\varphi_1, e_1)$ and $(\varphi_2, e_2)$ satisfying assertions $(i)$-$(iii)$. Then we have 
\begin{align}
-&\frac{\partial \varphi_i}{\partial t} + A^* \varphi_i + f_y[\cdot, \cdot]\varphi_i=-L_y[\cdot, \cdot]-e_i g_y[\cdot, \cdot] \ {\rm in} \ Q_\infty,  \  \varphi_i = 0 \ {\rm on} \ \Sigma_\infty, \  \lim_{T \to \infty} \|\varphi_i(T)\|_{L^2(\Omega)} = 0, \\
&L_u[\cdot, \cdot] -\varphi_i + g_u[\cdot, \cdot]e_i =0, 
\end{align} for $i = 1, 2$. 
  By subtracting equations, we get
\begin{align}
    -&\frac{\partial (\varphi_1-\varphi_2)}{\partial t} + A^*(\varphi_1-\varphi_2) + f_y[\cdot, \cdot](\varphi_1-\varphi_2)=-(e_1-e_2) g_y[\cdot, \cdot] \quad {\rm in} \ Q_\infty, \\
    &\varphi_1 - \varphi_2 = 0 \quad {\rm on} \ \Sigma_\infty, \\
    &\lim_{T \to \infty} \|(\varphi_1 - \varphi_2)(T)\|_{L^2(\Omega)} \le \lim_{T \to \infty}\left(\|\varphi_1(T)\|_{L^2(\Omega)} + \|\varphi_2(T)\|_{L^2(\Omega)}\right) = 0, \\
    &e_1-e_2=\frac{\varphi_1-\varphi_2}{g_u[\cdot, \cdot]}. 
\end{align}
 It follows that  
 \begin{align}
 \label{ik1}
     \begin{cases}
         -\dfrac{\partial (\varphi_1-\varphi_2)}{\partial t} + A^*(\varphi_1-\varphi_2) + \left(f_y[\cdot, \cdot] + \dfrac{g_y[\cdot, \cdot]}{g_u[\cdot, \cdot]}\right)(\varphi_1-\varphi_2)= 0 \quad {\rm in} \ Q_\infty, \\
    \varphi_1 - \varphi_2 = 0 \quad {\rm on} \ \Sigma_\infty,  \quad \lim_{T \to \infty} \|(\varphi_1 - \varphi_2)(T)\|_{L^2(\Omega)}.  \\
     \end{cases}
 \end{align}
 By Lemma \ref{Lemma-AE}, the equation (\ref{ik1}) has a unique solution $\varphi_1-\varphi_2 \equiv 0$, and hence $e_1-e_2 \equiv 0$.  
 Thus $(\varphi, e)$ is unique.     By this and (\ref{dk3}), we have 
\begin{align}
        &D_{(y, u)}^2\mathcal{L}(\bar y, \bar u, \varphi, e)[(y, v), (y, v)]=\int_{Q_\infty} \left(L_{yy}[x, t]y^2 + 2L_{yu}[x, t]yv + L_{uu}[x,t]v^2\right)dxdt  \nonumber \\
        + &\int_{Q_\infty} e(x, t)\left(g_{yy}[x, t]y^2 + 2g_{yu}[x, t]yv + g_{uu}[x, t]v^2\right)dxdt + \int_{Q_\infty} \varphi(x, t) f_{yy}[x, t]y^2dxdt \ge 0,
    \end{align} for all $(y, v) \in \mathcal C_0[(\bar y, \bar u)]$. We now take any $(y, v)\in \mathcal C[(\bar y, \bar u)]$. By the definition of $\mathcal C[(\bar y, \bar u)]$,  there exists a sequence $(y_k, v_k)\in \mathcal{C}_0[(\bar y, \bar u)]$ such that $(y_k, v_k)\to (y, v)$ in norm of  $W^{1,1}_2(0, \infty; D, H) \times L^2(Q_\infty)$. Since $\{(y_k, v_k)\} \subseteq \mathcal{C}_0[(\bar y, \bar u)]$, we have 
\begin{align}
    &\int_{Q_\infty} \left(L_{yy}[x, t]y_k^2 + 2L_{yu}[x, t]y_kv_k + L_{uu}[x,t]v^2\right)dxdt \nonumber \\
    + &\int_{Q_\infty} e(x, t)\left(g_{yy}[x, t]y_k^2 + 2g_{yu}[x, t]y_kv_k + g_{uu}[x,t]v_k^2\right)dxdt + \int_{Q_\infty} \varphi(x, t) f_{yy}[x, t]y_k^2dxdt \ge 0,  \label{NonnegativeCond2}
\end{align} for $k = 1, 2, \cdots$ 
Since $y_k\to y$ strongly in $W^{1,1}_2(0, \infty; D, H)$,  we have $y_k\to y$ strongly in $L^2(Q_\infty)$.  Letting $k\to\infty$ in  \eqref{NonnegativeCond2}, we obtain the assertion $(iv)$. Thus, the proof of the theorem is complete. 
\end{proof}

\section{Sufficient second-order optimality conditions}

In this section, we study sufficient optimality conditions for a local optimal solution to the problem (\ref{P1})-(\ref{P4}) in the case where $L(x, t, y, u) = \ell(x, t, y) + \frac{\nu}{2}u^2$ and $g(x, t, y, u) = \hat g(x, t, y) + \varepsilon u$, that is,
\begin{align}
    &J(y, u) = \int_0^\infty \int_\Omega \ell(x, t,  y(x, t))dxdt  + \frac{\nu}{2}  \int_0^\infty \int_\Omega u^2 dxdt  \to\inf, \label{P'1} \\
    &{\rm subject \  to} \ 
    \begin{cases}
        (y, u) \  {\rm satisfies} \ (1.2)-(1.3), \\
        a \le \hat g(x, t, y) +\varepsilon u(x, t)\leq b \quad \text{a.a.} \ (x, t)\in Q_\infty,
    \end{cases}  \label{P'2}
\end{align} where $\nu \ge 0$ and $\varepsilon > 0$. Note that when $\varepsilon > 0$ is small enough, the state-control constraint in (\ref{P'2}) may be seen as a regularization of the pure state constraint $a \le \hat g(x, t, y) \le b$ a.e. on $Q_\infty$, which does not satisfy the standard regularity condition.   

Let $\hat \phi: \Omega\times[0, \infty) \times\mathbb{R}\to\mathbb{R}$ be a mapping which stands for $\ell$ and $\hat g$. Assumptions $(H3)$ and $(H4)$ are restated in the following simpler form.  

\noindent $(H3')$ $(i)$ $\hat \phi$ is a Carath\'{e}odory  function and  for each $(x,t)\in \Omega\times [0, \infty)$, $\hat \phi(x, t, \cdot)$ is of class $C^2$ and satisfies the following property:  for each $M>0$, there exists $k_{\hat \phi,M}>0$ such that 
\begin{align}
    |\hat \phi(x, t, y_1)- \hat \phi(x, t, y_2)|+|\hat \phi_y(x, t, y_1)- \hat \phi_y(x, t, y_2)| +|\hat \phi_{yy}(x, t, y_1)- \hat \phi_{yy}(x, t, y_2)| \le k_{\hat \phi,M}|y_1-y_2|, 
\end{align}  for all $(x, t, y_i)\in \Omega\times[0, \infty)\times \mathbb{R}$ satisfying $|y_i|\le M$ with $i=1,2$. 

$(ii)$ For the function $\ell$, we further assume that $\ell(\cdot, \cdot, 0) \in L^1(Q_\infty)$, $\ell_y(\cdot, \cdot, 0) \in L^2(Q_\infty) \cap L^\infty(Q_\infty)$ and for each $M > 0$, there exists $k_{\ell, M} > 0$ such that
\begin{align}
    |\ell_{yy}(x, t, y)|   \le k_{\ell, M}, 
\end{align}
for a.a. $(x, t) \in Q_\infty$ and for all $y \in \mathbb R$ satisfying $|y| \le M$.

$(iii)$ For the function $\hat g$, we further assume that $\hat g(\cdot, \cdot, 0) \in L^2(Q_\infty) \cap L^\infty(Q_\infty)$ and for each $M > 0$, there exists $k_{\hat g, M} > 0$ such that
\begin{align}
    |\hat g_{y}(x, t, y)| +  |\hat g_{yy}(x, t, y)|  \le k_{\hat g, M}, 
\end{align}
for a.a. $(x, t) \in Q_\infty$ and for all $y \in \mathbb R$ satisfying $|y| \le M$.

 We use the same notation $\Phi$ for the feasible set of (\ref{P'1})-(\ref{P'2}). Let $\bar z = (\bar y, \bar u) \in \Phi$. The symbols $\hat \phi[x,t]$, $\hat \phi_y[x,t]$, etc.,
stand for $\hat \phi(x,t,\bar y(x,t))$,
$\hat \phi_y(x,t,\bar y(x,t))$, etc, respectively.

\noindent $(H4')$  $f_y[x, t] + \dfrac{1}{\varepsilon}\hat g_y[x, t] \ge 0$ a.a. $(x, t) \in Q_\infty$.

In the sequel, sufficient optimality conditions for the problem (\ref{P'1})-(\ref{P'2}) in the case $\nu>0$ are provided in Theorem \ref{Theorem 2}, while second-order optimality conditions without Tikhonov regularization, corresponding to the case $\nu=0$, are established in Theorem \ref{Theorem 3}.

\subsection{The case $\boldsymbol{\nu > 0}$}


To deal with second-order sufficient optimality conditions, we enlarge the critical cone $\mathcal{C}[\bar z]$ to $\mathcal{C}'[\bar z]$, consisting of pairs $(y, u) \in W^{1,1}_2(0, \infty; D, H) \times L^2(Q_\infty)$ satisfying the following conditions:
\begin{itemize}
\item [$(c'_1)$] $\displaystyle \int_{Q_\infty} \left(\ell_y[x, t]y(x, t) + \nu \bar u(x, t)u(x, t)\right)dxdt \le 0$,

\item [$(c'_2)$] $\dfrac{\partial y}{\partial t} + Ay + f_y[x, t]y = u \ {\rm in} \ Q_\infty, \quad  y(0) = 0 \ {\rm in} \ \Omega$, 

\item[$(c'_3)$] $\hat g_y[x, t] y(x, t) + \varepsilon u(x, t) \in T\left([a, b], \hat g[x, t] + \varepsilon \bar u(x, t)\right)$ for a.a. $(x, t) \in Q_\infty$.
\end{itemize}
\begin{theorem} 
\label{Theorem 2} 
Suppose that $(H1)$, $(H2)$, $(H3')$ and $(H4')$ are valid, there exist the multipliers $\varphi \in W^{1,1}_2(0, \infty; D, H) \cap L^\infty(Q_\infty)$ and $e \in L^2(Q_\infty) \cap L^\infty(Q_\infty)$ 
corresponding to $\bar z = (\bar y, \bar u)\in\Phi$ satisfying conclusions $(i), (ii)$ and $(iii)$ of Theorem \ref{Theorem 1} and the following strictly second-order condition:
\begin{align}
\label{StrictSOSCond}
    \int_{Q_\infty} \left(\ell_{yy}[x, t] +  e \hat g_{yy}[x, t] +  \varphi f_{yy}[x, t]\right)y^2 dxdt +  \nu \int_{Q_\infty} v^2dxdt > 0, \quad \forall (y, v)\in\mathcal{C}'[(\bar y, \bar u)]\setminus\{(0,0)\}.
\end{align} 
Furthermore, assume that
\begin{align}
\label{DKKA}
    \ell_{yy}[x, t] - \frac{\nu}{\varepsilon}\bar u(x, t)\hat g_{yy}[x, t] \ge 0, \quad a.a. \ (x, t) \in Q_\infty. 
\end{align}
Then there exist numbers $\epsilon>0$ and $\kappa > 0$ such that 
\begin{align}
    J(y, u)\geq J(\bar y, \bar u) + \frac{\kappa}{2} \|u-\bar u\|_{L^2(Q_\infty)}^2,  \quad \forall (y, u)\in\Phi \ {such \ that} \ \|u  -  \bar u\|_{L^2(Q_\infty) \cap L^\infty(Q_\infty)}  \le \varepsilon.
\end{align}
\end{theorem}
\begin{remark}{\rm The proof of Theorem~\ref{Theorem 2} below follows ideas similar to those used in the proof of \cite[Theorem 3.2]{Khanh-2024}. However, unlike in the finite-horizon case, the embedding of $W^{1,1}_2(0, \infty; D, H)$ into $L^2(Q_\infty)$ is not compact. Consequently, for a bounded sequence in this space, we can generally obtain only weak convergence (up to a subsequence), whereas strong convergence can be established in the finite-horizon setting. This lack of compactness requires to develop some additional techniques. In particular, condition (\ref{DKKA}) plays a crucial role in establishing the sequential weak lower semicontinuity of the functional defined in \eqref{sscp1.7}. Without this condition, the present proof strategy cannot be completed.}
\end{remark} 
Let us give an example showing that $\ell$, $f$ and $\hat g$ satisfy $(H2)$, $(H3')$,  $(H4')$ and condition \eqref{DKKA}.
\begin{example}{\rm 
     Consider the problem (\ref{P'1})-(\ref{P'2}) with $\ell(x, t, y) = \frac{1}{2}(y - y_d)^2$, $y_d \in L^2(Q_\infty) \cap L^\infty(Q_\infty)$, $f(x, t, y) = \frac{1}{3}y^3 + y$ and mixed constraint
     \begin{align*}
         -2 \le y^2(x, t) + u(x, t) \le \frac{1}{3}, \quad {\rm a.a.} \ (x, t) \in Q_\infty.
     \end{align*}
     Let $\nu = \varepsilon = 1$. It's easy to see that $(H2)$ is valid for $f$, $(H3')$ is valid for $\ell$ and $\hat g$. In this case, we have $f_y(x, t, y) + \frac{1}{\varepsilon} \hat g_y(x, t, y) = y^2 + 1 + 2y = (y+1)^2 \ge 0$ for all $y \in \mathbb R$. Hence $(H4')$ is valid. Moreover, if $(\bar y, \bar u) \in \Phi$ is a feasible point then $-2 \le \bar y^2 + \bar u \le \frac{1}{3}$,    hence $\bar u \le \frac{1}{3} - \bar y^2 \le \frac{1}{3}$ a.e. on $Q_\infty$. So, we have
     \begin{align*}
         \ell_{yy}[x, t] - \frac{\nu}{\varepsilon}\bar u(x, t)\hat g_{yy}[x, t] = 1 - 2\bar u(x, t) \ge 1 - \frac{2}{3} = \frac{1}{3} > 0, \quad {\rm a.a.} \ (x, t) \in Q_\infty.
     \end{align*}
     Thus condition \eqref{DKKA} is satisfied. 
     }
\end{example}
\textbf{Proof of Theorem \ref{Theorem 2}.} 
Note that the Lagrange function in this case is given by:
\begin{align}
\label{LagrangeFunction2.1}
    &\mathcal L(y, u, \varphi, e) = \int_{Q_\infty}\left[\ell(x, t,  y(x, t)) + \frac{\nu}{2}u^2 \right]dxdt \nonumber \\ 
    + &\int_{Q_\infty}\left[y\Big(-\frac{\partial \varphi}{\partial t} + A^* \varphi\Big) + \left(f(x, t, y) - u\right)\varphi + e\left(\hat g(x, t, y) + \varepsilon u\right) \right]dxdt - \int_\Omega \varphi(0)y_0 dx.  
\end{align}
By $(i)$-$(ii)$ of Theorem \ref{Theorem 1},  we have $ D_{(y, u)}\mathcal{L}(\bar y, \bar u, \varphi, e) = 0$. And  (\ref{StrictSOSCond}) can be equivalently rewritten as
\begin{align}
    D_{(y, u)}^2\mathcal{L}(\bar y, \bar u, \varphi, e)[d, d] > 0,  \quad \forall d =  (y, v)\in\mathcal{C}'[(\bar y, \bar u)]\setminus\{(0,0)\}.
\end{align}
Suppose to the contrary that the conclusion were
false. Then, we could find sequences $\{(y_n, u_n)\}\subset \Phi$ and $\{\gamma_n\}\subset \mathbb{R}_+$ such that $y_n\to \bar y$ in $Y$, $u_n\to \bar u$ in $U$,  $\gamma_n\to 0^+$ and
\begin{equation}\label{Iq1}
J(y_n, u_n)< J(\bar y, \bar u) +\gamma_n\|u_n-\bar u\|_{L^2(Q_\infty)}^2. 
\end{equation} If $u_n=\bar u$ then by the uniqueness we have $y_n=\bar y$. This leads to  $J(\bar y, \bar u)< J(\bar y, \bar u) + 0$ which is absurd. Therefore, we can assume that $u_n\ne \bar u$ for  all $n\geq 1$. 
Define $t_n= \|u_n- \bar u\|_{L^2(Q_\infty)}$, $\zeta_n= \frac{y_n-\bar y}{t_n}$ and $v_n= \frac{u_n-\bar u}{t_n}$.  Then $t_n\to 0^+$ and $\|v_n \|_{L^2(Q_\infty)}=1$. By the reflexivity of  $L^2(Q_\infty)$, we may assume that $v_n \rightharpoonup v  \quad {\rm in} \  L^2(Q_\infty)$.
From the above, we have
\begin{equation}\label{KeyIq2}
J(y_n, u_n)- J(\bar y, \bar u)\leq t_n^2 \gamma_n \leq o(t_n^2).
\end{equation} 

Now we split the proof into several steps. 

\noindent \textbf{Step 1.} 
Showing that $\zeta_n$ converges weakly to some $\zeta$ in $W^{1,1}_2(0, \infty; D, H)$.

Subtracting the equations satisfied by $y_n$ and $\bar y$, we obtain
\begin{align}
\label{Zn}
     &\frac{\partial (y_n-\bar y)}{\partial t}+ A(y_n-\bar y) +f(x, t, y_n)-f(x, t, \bar y) = u_n-\bar u  \ {\rm in} \ Q_\infty, \quad  (y_n-\bar y)(0) = 0 \ {\rm in} \ \Omega. 
\end{align}
 By Taylor's expansion, we have 
\begin{align}
\label{Zn-f}
f(x, t, y_n)-f(x, t,  \bar y)=f_y(x, t ,\bar y +\theta_n(y_n-\bar y)) (y_n-\bar y), \quad  0\leq\theta_n(x, t)\le 1. 
\end{align} Such a function $\theta_n$ does exist and it is measurable (see for instance, \cite[at the end of p. 23]{Khanh-2024} for a proof of this). 
 From (\ref{Zn}) and (\ref{Zn-f}), we get
\begin{align}
\label{Zn2}
     \frac{\partial \zeta_n}{\partial t}+ A\zeta_n +f_y(x, t, \bar y+\theta_n (y_n-\bar y)\zeta_n = v_n, \quad \zeta_n(0)=0.
\end{align} 
Since $u_n, \bar u \in U$,  we have $v_n  \in U = L^2(Q_\infty) \cap L^\infty(Q_\infty)$.  
By Lemma \ref{Lemma-stateEq}, there exists $C>0$ such that 
\begin{align}
\label{bcccC}
\|\zeta_n\|_{W^{1, 1}_2(0, \infty; D, H)}\leq  C\|v_n\|_{L^2(Q_\infty)}=C, 
\end{align} 
which implies that  $\{\zeta_n\}$ is bounded in $W^{1, 1}_2(0, \infty; D, H)$. Without loss of generality, we may assume that $\zeta_n\rightharpoonup \zeta$ in $W^{1,1}_2(0,\infty, D, H)$. 

\noindent \textbf{Step 2.} Showing that $(\zeta, v) \in \mathcal{C}'[(\bar y, \bar u)]$.

By  passing to the limit,   we deduce from  \eqref{Zn2} that
\begin{align}\label{Z-Eq-C2}
     \frac{\partial \zeta}{\partial t}+ A\zeta +f_y[x, t]\zeta = v, \quad \zeta(0)=0, 
\end{align}
which implies that conditions $(c_2')$ of  $\mathcal{C}'[(\bar y, \bar u)]$ is valid. 
By a Taylor expansion, we have from \eqref{KeyIq2} that
\begin{equation}\label{CriticalCon1}
\int_{Q_\infty} \ell_y(x,t, \bar y + \hat \theta_n(y_n-\bar y))\zeta_n dxdt + \frac{\nu}{2} \int_{Q_\infty} (u_n + \bar u) v_n dxdt\le \frac{o(t^2_n)}{t_n},
\end{equation}  where $0\leq \hat \theta_n(x, t) \le 1$.  Since $y_n\to \bar y$ in $L^\infty (Q_\infty)$  and $u_n\to \bar u$ in $L^\infty (Q_\infty)$, there exists $M>0$ such that 
\begin{align*}
    |u_n(x, t))|, |\bar y(x, t) +\hat \theta_n(x,t)(y_n(x,t)-\bar y(x,t)| \leq M+ \|\bar y\|_{L^\infty(Q_\infty)} +\|\bar u\|_{L^\infty(Q_\infty)}, \quad {\rm a.a.} \ (x, t) \in Q_\infty.  
\end{align*}
 By $(H3')$, there exists $k_{\ell, M} > 0$ such that 
\begin{align}
\label{sscp1.01}
|\ell_y(x, t, \bar y(x, t) + \hat \theta_n(y_n(x,t)-\bar y(x,t)) - \ell_y(x, t, \bar y(x, t))|
\le k_{\ell, M}|y_n(x, t)-\bar y(x, t) |, 
\end{align} for a.a. $(x, t) \in Q_\infty$. 
It follows that 
\begin{align}
\|\ell_y(\cdot, \cdot, \hat \theta_n(y_n-\bar y))- \ell_y(\cdot, \cdot, \bar y)\|_{L^2(Q_\infty)}  \le k_{\ell, M}\|y_n - \bar y\|_{L^2(Q_\infty)}\to 0 \quad {\rm as} \ n\to\infty.
\end{align} 
Letting $n\to\infty$  we deduce from \eqref{CriticalCon1} that
\begin{align}
\label{c1}
\int_{Q_\infty}(\ell_y[x,t]\zeta(x,t)+ \nu \bar u(x, t) v(x,t))dxdt \le 0. 
\end{align} Hence condition $(c_1')$  of  $\mathcal{C}'[(\bar y, \bar u)]$ is valid.  It remains to verify  $(c_3')$. Recall that $G(y, u)(x, t) = \hat g(x, t, y) + \varepsilon u(x, t)$. Since $(y_n, u_n)\in\Phi$, we have $G(y_n, u_n) \in K_\infty$ for $n = 1, 2, \cdots$. By the Taylor expansion, there exists $0 \le \theta_{1n}(x, t) \le 1$ such that
\begin{align}
\label{c1.xxx}
    \hat g_y(\cdot, \cdot, \bar y + \theta_{1n}(y_n - \bar y)) \zeta_n + \varepsilon v_n 
    &= \frac{1}{t_n} [G(y_n, u_n) - G(\bar y, \bar u)] \in \frac{1}{t_n} [K_\infty - G(\bar y, \bar u)] \subseteq \frac{1}{t_n} [K_2-G(\bar y, \bar u)] \nonumber \\
    &\subseteq {\rm cone}(K_2 - G(\bar y, \bar u))  
    \subseteq T_{L^2(Q_\infty)}(K_2; G(\bar y, \bar u)), 
\end{align}
where $K_2:=\{v\in L^2(Q_\infty): a \le  v(x, t)\le b\quad {\rm a.a.}\ (x,t)\in Q_\infty\} = K_\infty$, and  
 $T_{L^2(Q_\infty)}(K_2; G(\bar y, \bar u))$ is the tangent cone to $K_2$ at $G(\bar y, \bar u)$ in $L^2(Q_\infty)$. Since $T_{L^2(Q_\infty)}(K_2; G(\bar y, \bar u))$ is a closed convex subset of $L^2(Q_\infty)$, it is a weakly closed set of $L^2(Q_\infty)$ and so $T_{L^2(Q_\infty)}(K_2; G(\bar y, \bar u))$ is sequentially weakly closed. By a simple argument, we can show that $\hat g_y(\cdot, \cdot, \bar y + \theta_{1n}(y_n - \bar y)) \zeta_n + \varepsilon v_n \rightharpoonup \hat g_y[\cdot, \cdot] \zeta + \varepsilon v$ in $L^2(Q_\infty)$.  
 Letting $n\to\infty$, we obtain from (\ref{c1.xxx}) that 
\begin{align}
    \hat g_y[\cdot, \cdot] \zeta + \varepsilon v \in T_{L^2(Q_\infty)}(K_2; G(\bar y, \bar u)).
\end{align} By Lemma 2.4 in \cite{Kien-2017}, we have 
\begin{align}
    T_{L^2(Q_\infty)}(K_2; G(\bar y, \bar u))=\{ v\in L^2(Q_\infty): v(x, t)\in T([a, b]; \hat g[x, t] + \varepsilon \bar u(x, t))\quad {\rm a.a.}\ (x, t)\in Q_\infty\}.
\end{align}
 It follows that 
\begin{align}
    \hat g_y[x, t] \zeta(x,t) + \varepsilon v(x,t)\in T([a, b]; \hat g[x, t] + \varepsilon \bar u(x, t)),   \quad {\rm a.a.}\ (x, t)\in Q_\infty.
\end{align} Hence $(c_3')$ is satisfied. Consequently, $(\zeta,v)\in\mathcal{C}'[(\bar y, \bar u)]$ and the claim is justified. 

\noindent \textbf{Step 3.} Showing that  $(\zeta, v)=0$.  

It follows from  $(iii)$ of Theorem {\ref{Theorem 1}} that $\langle e, G(y_n, u_n) - G(\bar y, \bar u)\rangle \leq 0$.  By \eqref{LagrangeFunction2.1} and  \eqref{Zn}, we have 
\begin{align}
\label{LagrangeFunction3}
&\mathcal{L}(y_n, u_n, \varphi, e)-\mathcal{L}(\bar y,\bar u, \varphi, e)=J(y_n, u_n)-J(\bar y, \bar u)  \notag\\ 
&+\int_{Q_\infty} [(y_n-\bar y)[-\frac{\partial \varphi}{\partial t} +A^*\varphi] +\varphi (f(y_n)-f(\bar y)) -\varphi(u_n-\bar u)  + e(G(y_n, u_n) - G(\bar y, \bar u))]dxdt \nonumber \\
&=J(y_n, u_n)-J(\bar y, \bar u)\notag \\  
&+\int_{Q_\infty}[\varphi \big(\frac{\partial (y_n-y)}{\partial t} +A(y_n-\bar y) +(f(y_n)-f(\bar y)- (u_n-\bar u)\big)+ e(G(y_n, u_n) - G(\bar y, \bar u))] dxdt\notag\\
&\leq J(y_n, u_n)-J(\bar y, \bar u)\leq o(t_n^2).
\end{align} Using   a second-order Taylor expansion, we have from  \eqref{LagrangeFunction3} that
\begin{align}
\label{LagrangeFunction3xxx}
o(t_n^2) &\ge \mathcal{L}(y_n, u_n, \varphi, e)-\mathcal{L}(\bar y,\bar u, \varphi, e)  \nonumber \\
&= \int_{Q_\infty} \left(t_n\ell_y[x,t]\zeta_n  +\frac{t_n^2}2\ell_{yy}(x,t,\bar y+\theta_{2n}(y_n-\bar y))\zeta_n^2\right)dxdt
+\int_{Q_\infty}\left(t_n \nu \bar u v_n+ \frac{t_n^2}2 \nu v_n^2\right)dxdt \nonumber  \\
&+\int_{Q_\infty}\left[t_n \left(-\frac{\partial \varphi}{\partial t} +A^*\varphi + f_y[x, t]\varphi\right) \zeta_n   +\frac{t_n^2}{2} \varphi f_{yy}(x, t, \bar y +\theta_{3n}(y_n-\bar y)) \zeta_n^2 - t_n \varphi v_n\right]dxdt  \nonumber \\ 
&+ \int_{Q_\infty} e(x, t)\left[t_n \hat g_y[x,t]\zeta_n  +\frac{t_n^2}2\hat g_{yy}(x,t,\bar y+\theta_{4n}(y_n-\bar y))\zeta_n^2  +  t_n \varepsilon v_n\right]dxdt \nonumber 
 \\
&=\frac{t_n^2}2\int_{Q_\infty}\left[\ell_{yy}(x,t,\bar y+\theta_{2n}(y_n-\bar y))\zeta_n^2  + \nu v_n^2 + \varphi f_{yy}(x, t, \bar y +\theta_{3n}(y_n-\bar y)) \zeta_n^2\right] dxdt  \nonumber \\ 
&+ \frac{t_n^2}2\int_{Q_\infty} e(x, t)\hat g_{yy}(x,t,\bar y+\theta_{4n}(y_n-\bar y))\zeta_n^2 dxdt, 
\end{align} where $0\le \theta_{kn}(x, t) \le 1$. By $D_{(y,u)}\mathcal{L}(\bar y, \bar u, \varphi, e)=0$,  it follows from (\ref{LagrangeFunction3xxx}) that
\begin{align}
\label{NonnegativeCond4}
\frac{o(t_n^2)}{t_n^2} &\ge \int_{Q_\infty}\left[\ell_{yy}(x,t,\bar y+\theta_{2n}(y_n-\bar y))\zeta_n^2  + \varphi f_{yy}(x, t, \bar y +\theta_{3n}(y_n-\bar y)) \zeta_n^2    \right]dxdt \nonumber \\
&+ \int_{Q_\infty} e(x, t)\hat g_{yy}(x,t,\bar y+\theta_{4n}(y_n-\bar y))\zeta_n^2 dxdt   +  \int_{Q_\infty} \nu v_n^2 dxdt.
\end{align}
By condition $(ii)$ of Theorem \ref{Theorem 1}, we have 
\begin{align}
\label{sscp1.1}
    e(x, t) = \frac{1}{\varepsilon}\left(\varphi(x, t) - \nu \bar u(x, t)\right), \quad (x, t) \in Q_\infty. 
\end{align}
Inserting (\ref{sscp1.1}) into (\ref{NonnegativeCond4}), we obtain 
\begin{align}
\label{sscp1.2}
\frac{o(t_n^2)}{t_n^2}
\ge {}
&\int_{Q_\infty}
\left[
\ell_{yy}\big(x,t,\bar y+\theta_{2n}(y_n-\bar y)\big)
-\frac{1}{\varepsilon}
\nu\bar u(x,t) \hat g_{yy}\big(x,t,\bar y+\theta_{4n}(y_n-\bar y)\big)
\right]\zeta_n^2\,dxdt
\nonumber\\
&+
\int_{Q_\infty}
\varphi(x,t)
\left[
f_{yy}\big(x,t,\bar y+\theta_{3n}(y_n-\bar y)\big) 
+\frac{1}{\varepsilon}
\hat g_{yy}\big(x,t,\bar y+\theta_{4n}(y_n-\bar y)\big)
\right]\zeta_n^2\,dxdt
\nonumber\\
&+\nu\int_{Q_\infty}v_n^2dxdt  =: I_1 + I_2 + I_3. 
\end{align}  We now evaluate $I_i$, $1 \le i \le 3$. Firstly, we have 
\begin{align}
\label{sscp1.3}
    &I_1 = \nonumber \\
    &\int_{Q_\infty}
\Big[\left(\ell_{yy}\big(x,t,\bar y+\theta_{2n}(y_n-\bar y)\big) - \ell_{yy}[x, t]\right) 
-\frac{1}{\varepsilon}
\nu\bar u(x,t) \left(\hat g_{yy}\big(x,t,\bar y+\theta_{4n}(y_n-\bar y)\big) -  \hat g_{yy}[x, t]\right)
\Big]\zeta_n^2\,dxdt \nonumber \\
+ &\int_{Q_\infty} \Big(\ell_{yy}[x, t] - \frac{1}{\varepsilon} \nu \bar u(x, t) \hat g[x, t]\Big) \zeta_n^2 dxdt  =: I_{11} + I_{12}. 
\end{align}
By similar arguments as in (\ref{sscp1.01}), we have 
\begin{align}
    &\|\ell_{yy}\big(\cdot, \cdot,\bar y+\theta_{2n}(y_n-\bar y)\big) - \ell_{yy}[\cdot, \cdot]\|_{L^\infty(Q_\infty)}  \le k_{\ell, M} \|y_n - \bar y\|_{L^\infty(Q_\infty)}  \to 0 \quad {\rm as} \ n \to \infty, \label{sscp1.4}  \\
    &\|\hat g_{yy}\big(\cdot, \cdot,\bar y+\theta_{4n}(y_n-\bar y)\big) -  \hat g_{yy}[\cdot, \cdot]\|_{L^\infty(Q_\infty)}  \le k_{\hat g, M} \|y_n - \bar y\|_{L^\infty(Q_\infty)}  \to 0 \quad {\rm as} \ n \to \infty.  \label{sscp1.5}
\end{align}
It follows from (\ref{sscp1.4}), (\ref{sscp1.5}) and $\|\zeta_n\|_{L^2(Q_\infty)} \le C$ that $\lim_{n\to\infty}I_{11} =  0$.  By (\ref{DKKA}), the functional
\begin{align}
    \label{sscp1.7}
    \xi  \mapsto \int_{Q_\infty} \Big(\ell_{yy}[x, t] - \frac{1}{\varepsilon} \nu \bar u(x, t) \hat g[x, t]\Big) \xi^2 dxdt
\end{align}
is convex and so it is sequentially weakly lower semicontinuous. Therefore, we have
\begin{align}
\label{sscp1.9}
    \lim\limits_{n\to\infty}I_{1} = \lim\limits_{n\to\infty}I_{12} \ge  \liminf\limits_{n\to\infty}I_{12} \ge \int_{Q_\infty} \Big(\ell_{yy}[x, t] - \frac{1}{\varepsilon} \nu \bar u(x, t) \hat g[x, t]\Big) \zeta^2 dxdt.
\end{align}
For $I_2$, we have 
\begin{align}
\label{sscp1.71}
I_2 &= 
    \int_{Q_\infty}
\varphi
\Big(
f_{yy}\big(x,t,\bar y+\theta_{3n}(y_n-\bar y)\big) 
+\frac{1}{\varepsilon}
\hat g_{yy}\big(x,t,\bar y+\theta_{4n}(y_n-\bar y)\big)  -  f_{yy}[x, t] - \frac{1}{\varepsilon}\hat g_{yy}[x, t]
\Big)\zeta_n^2\,dxdt \nonumber \\
&+  \int_{Q_\infty}
\varphi
\Big(
f_{yy}[x, t] + \frac{1}{\varepsilon}\hat g_{yy}[x, t] \Big)\zeta_n^2dxdt  =: I_{21} + I_{22}. 
\end{align}
Similarity to (\ref{sscp1.4}), (\ref{sscp1.5}) and using the boundedness of $\varphi$ in $L^\infty(Q_\infty)$ and $\|\zeta_n\|_{L^2(Q_\infty)} \le C$, we can show that  $\lim\limits_{n\to\infty}I_{21} =  0$. For $I_{22}$, we have
\begin{align}
\label{sscp1.81}
    \left|I_{22}  - \int_{Q_\infty}\varphi\Big(f_{yy}[x, t] + \frac{1}{\varepsilon}\hat g_{yy}[x, t] \Big)\zeta^2dxdt\right| 
    &\le \int_{Q_\infty} \left|\varphi \Big(f_{yy}[x, t] + \frac{1}{\varepsilon}\hat g_{yy}[x, t] \Big) (\zeta_n^2 - \zeta^2)\right| dxdt \nonumber \\
    &\le \hat M \int_{Q_\infty} \left|\varphi (\zeta_n^2 - \zeta^2)\right| dxdt, 
\end{align}
where $\hat M := \|f_{yy}[\cdot, \cdot] + \frac{1}{\varepsilon}\hat g_{yy}[\cdot, \cdot]\|_{L^\infty(Q_\infty)} < \infty$. Since $\varphi$ is solution to the adjoint equation in $(i)$ of Theorem \ref{Theorem 1}, ${\lim}_{T \to \infty}\|\varphi(T)\|_{L^2(\Omega)} = 0$. Hence, for each $\varepsilon > 0$, there exists $T_\varepsilon > 0$ such that $\|\varphi(t)\|_{L^2(\Omega)} < \varepsilon $ for all $t \ge T_\varepsilon$.  We then have 
\begin{align}
\label{sscp1.82}
    \int_{Q_\infty} \left|\varphi (\zeta_n^2 - \zeta^2)\right| dxdt = \int_{Q_{T_\varepsilon}} \left|\varphi (\zeta_n^2 - \zeta^2)\right| dxdt + \int_{T_\varepsilon}^\infty \int_\Omega \left|\varphi (\zeta_n^2 - \zeta^2)\right| dxdt, 
\end{align}  where $Q_{T_\varepsilon} := \Omega \times (0, T_\varepsilon)$. 
On the other hand, the convergence $\zeta_n \rightharpoonup \zeta$ in $W^{1,1}_2(0, \infty; D, H)$ implies that $\zeta_n \to \zeta$ in $L^2(Q_{T_\varepsilon})$. From this fact and $\varphi \in L^\infty(Q_\infty)$, we deduce that
\begin{align}
\label{sscp1.83}
    \lim\limits_{n\to\infty} \int_{Q_{T_\varepsilon}} \left|\varphi (\zeta_n^2 - \zeta^2)\right| dxdt  = 0. 
\end{align}
By H\"{o}lder's inequality in $L^2(\Omega)$ and the Cauchy-Schwarz
inequality with respect to the time variable, we obtain
\begin{align}
\label{sscp1.84}
&\int_{T_\varepsilon}^{\infty}\int_\Omega
\left|\varphi(\zeta_n^2-\zeta^2)\right|\,dx\,dt
\leq \int_{T_\varepsilon}^{\infty}
\|\varphi(t)\|_{L^2(\Omega)}
\|\zeta_n(t)-\zeta(t)\|_{L^4(\Omega)}
\|\zeta_n(t)+\zeta(t)\|_{L^4(\Omega)}\,dt \nonumber \\
&\leq \varepsilon
\int_{T_\varepsilon}^{\infty}
\|\zeta_n(t)-\zeta(t)\|_{L^4(\Omega)}
\|\zeta_n(t)+\zeta(t)\|_{L^4(\Omega)}\,dt  \le \varepsilon
\|\zeta_n-\zeta\|_{L^2(T_\varepsilon,\infty;L^4(\Omega))}
\|\zeta_n+\zeta\|_{L^2(T_\varepsilon,\infty;L^4(\Omega))} \nonumber \\
&\le C_1 \varepsilon
\|\zeta_n-\zeta\|_{L^2(T_\varepsilon,\infty;H_0^1(\Omega))}
\|\zeta_n+\zeta\|_{L^2(T_\varepsilon,\infty;H_0^1(\Omega))} \nonumber \\
&\le C_1 \varepsilon
\|\zeta_n-\zeta\|_{W^{1,1}_2(0, \infty;D, H)}
\|\zeta_n+\zeta\|_{W^{1,1}_2(0, \infty;D, H)}  \le C_2 \varepsilon,  
\end{align}
for some $C_2 > 0$ independent of $n$ and $\varepsilon$.  Here we use the facts that $H_0^1(\Omega) \hookrightarrow L^4(\Omega)$ for $N = 2, 3$ and $\|\zeta_n\|_{W^{1, 1}_2(0, \infty; D, H)}\le C$ for all $n$ as in (\ref{bcccC}). Combining (\ref{sscp1.82}), (\ref{sscp1.83}) and (\ref{sscp1.84}), we have 
\begin{align}
\label{sscp1.85}
    \lim\limits_{n\to\infty} \int_{Q_\infty} \left|\varphi (\zeta_n^2 - \zeta^2)\right| dxdt  \le C_2 \varepsilon, \quad \forall \varepsilon > 0,   
\end{align}
which implies that 
\begin{align}
\label{sscp1.86}
    \lim\limits_{n\to\infty} \int_{Q_\infty} \left|\varphi (\zeta_n^2 - \zeta^2)\right| dxdt  = 0.  
\end{align}
It follows from (\ref{sscp1.81}) and (\ref{sscp1.86}) that
\begin{align}
\label{sscp1.87}
    \lim\limits_{n\to\infty} I_{22} =  \int_{Q_\infty}\varphi\Big(f_{yy}[x, t] + \frac{1}{\varepsilon}\hat g_{yy}[x, t] \Big)\zeta^2dxdt.
\end{align}
From this and $\lim\limits_{n\to\infty}I_{21} =  0$, we get
\begin{align}
\label{sscp1.88}
    \lim\limits_{n\to\infty} I_{2} =  \int_{Q_\infty}\varphi\Big(f_{yy}[x, t] + \frac{1}{\varepsilon}\hat g_{yy}[x, t] \Big)\zeta^2dxdt.
\end{align}
From (\ref{sscp1.9}), (\ref{sscp1.88}) and $v_n \rightharpoonup v$ in $L^2(Q_\infty)$, letting $n \to \infty$ in (\ref{sscp1.2}), we obtain
\begin{align}
\label{sscp1.881}
0 \ge  &\int_{Q_\infty} \Big(\ell_{yy}[x, t] - \frac{1}{\varepsilon} \nu \bar u(x, t) \hat g[x, t]\Big) \zeta^2 dxdt + \int_{Q_\infty}\varphi\Big(f_{yy}[x, t] + \frac{1}{\varepsilon}\hat g_{yy}[x, t] \Big)\zeta^2dxdt + \nu \int_{Q_\infty} v^2 dxdt \nonumber \\
= &\int_{Q_\infty} \Big(\ell_{yy}[x, t] +  e \hat g_{yy}[x, t] +  \varphi f_{yy}[x, t]\Big)y^2 dxdt +  \nu \int_{Q_\infty} v^2dxdt.
\end{align}
Here we use $- \frac{1}{\varepsilon}\nu \bar u + \frac{1}{\varepsilon}\varphi =  e$, the sequential weakly lower semicontinuity of the functional $\xi \mapsto \int_{Q_\infty} \nu \xi^2 dxdt$ for $\nu > 0$. It follows from this and (\ref{StrictSOSCond}) that  $(\zeta, v)=(0, 0)$.

\noindent \textbf{Step 4.} Showing a contradiction. 
 
Finally, from (\ref{sscp1.2}) and  $\|v_n\|_{L^2(Q)}=1$, we have 
\begin{align}
\label{sscp1.2221112}
\frac{o(t_n^2)}{t_n^2}
\ge {}
&\int_{Q_\infty}
\left[
\ell_{yy}\big(x,t,\bar y+\theta_{2n}(y_n-\bar y)\big)
-\frac{1}{\varepsilon}
\nu\bar u(x,t) \hat g_{yy}\big(x,t,\bar y+\theta_{4n}(y_n-\bar y)\big)
\right]\zeta_n^2\,dxdt
\nonumber\\
+ &\int_{Q_\infty}
\varphi(x,t)
\left[
f_{yy}\big(x,t,\bar y+\theta_{3n}(y_n-\bar y)\big) 
+\frac{1}{\varepsilon}
\hat g_{yy}\big(x,t,\bar y+\theta_{4n}(y_n-\bar y)\big)
\right]\zeta_n^2\,dxdt + \nu.
\end{align}
By letting $n\to\infty$ in (\ref{sscp1.2221112}) and using $(\zeta, v)=(0, 0)$, we get $0\ge \nu > 0$ which is impossible.

\noindent Therefore, the proof of  theorem is complete.   
\hfill $\square$

\subsection{Second-order optimality without Tikhonov regularization: $\boldsymbol{\nu = 0}$}


In this section, we establish sufficient optimality conditions for the problem (\ref{P'1})-(\ref{P'2}) with $\nu = 0$. Note that in the proof of Theorem~\ref{Theorem 2}, the conditions $\nu > 0$ and \eqref{DKKA} together guarantee that the quadratic form $D_{(y,u)}^2\mathcal{L}(\bar y, \bar u, \varphi, e)$ is sequentially weakly lower semicontinuous. Without these conditions, the proof strategy used in Theorem~\ref{Theorem 2} breaks down. To overcome this difficulty, we use the critical cone $\mathcal C^\tau[\bar z]$ instead of $\mathcal C'[\bar z]$ and exploit direct estimates based on the Lagrangian function. Here $\mathcal C^\tau[\bar z]$ for $\tau > 0$,  consists  of pairs $(y, u) \in Y \times U$ satisfying the following conditions:
\begin{itemize}
\item [$(c''_1)$] $\displaystyle \int_{Q_\infty} \ell_y[x, t]y(x, t) dxdt \le \tau \|y\|_{L^2(Q_\infty)}$,  

\item [$(c''_2)$] $\dfrac{\partial y}{\partial t} + Ay + f_y[x, t]y = u \ {\rm in} \ Q_\infty, \quad  y(0) = 0 \ {\rm in} \ \Omega$, 

\item[$(c''_3)$] $\hat g_y[x, t] y(x, t) + \varepsilon u(x, t) \ge 0$ a.a. $(x, t) \in \Gamma_a$ and $\hat g_y[x, t] y(x, t) + \varepsilon u(x, t) \le 0$ a.a. $(x, t) \in \Gamma_b$, 
\end{itemize}  where $\Gamma_a := \{(x, t) \in Q_\infty: \hat g[x, t] + \varepsilon \bar u(x, t) = a\}$ and $\Gamma_b := \{(x, t) \in Q_\infty: \hat g[x, t] + \varepsilon \bar u(x, t) = b\}$. 

The Lagrange function now becomes
\begin{align}
    &\mathcal L(y, u, \varphi, e) = \int_{Q_\infty}\ell(x, t,  y(x, t)) dxdt \nonumber \\ 
    &+ \int_{Q_\infty}\left[y\Big(-\frac{\partial \varphi}{\partial t} + A^* \varphi\Big) + (f(x, t, y) - u)\varphi + e\left(\hat g(x, t, y) + \varepsilon u\right) \right]dxdt - \int_\Omega \varphi(0)y_0 dx.  
\end{align}

\begin{theorem} 
\label{Theorem 3} 
Suppose that $(H1)$, $(H2)$, $(H3')$ and $(H4')$ are valid, there exist the multipliers $\varphi \in W^{1,1}_2(0, \infty; D, H) \cap L^\infty(Q_\infty)$ and $e \in L^2(Q_\infty) \cap L^\infty(Q_\infty)$ 
corresponding to $\bar z = (\bar y, \bar u)\in\Phi$ satisfying conclusions $(i)$-$(iii)$ of Theorem \ref{Theorem 1} and there exist positive
constants $\gamma, \tau > 0$ such that
\begin{align}
\label{StrongSOC}
    \int_{Q_\infty} \left(\ell_{yy}[x, t] +  e \hat g_{yy}[x, t] +  \varphi f_{yy}[x, t]\right)y^2 dxdt  \ge \gamma  \|y\|^2_{L^2(Q_\infty)},  \quad \forall (y, v)\in\mathcal{C}^\tau[(\bar y, \bar u)].
\end{align}
Then there exist numbers $\varrho > 0$ and $\kappa > 0$ such that 
\begin{align}
\label{KQC}
    J(y, u)\geq J(\bar y, \bar u) + \frac{\kappa}{2} \|y-\bar y\|_{L^2(Q_\infty)}^2,  \quad \forall (y, u)\in\Phi \ {such \ that} \ \|y  -  \bar y\|_{L^2(Q_\infty) \cap L^\infty(Q_\infty)}  \le \varrho.
\end{align}
\end{theorem}

\noindent  \begin{proof} 
      Fix $z = (y,u) \in \Phi$ such that $\|y  -  \bar y\|_{L^2(Q_\infty) \cap L^\infty(Q_\infty)}  \le 1$. Define 
\begin{align}
\label{DNzhat}
    \hat z_w := \frac{1}{\varepsilon} \Big(G(z) - G(\bar z)\Big). 
\end{align}
 Since $G : Y \times U \to E$, we have $\hat z_w \in E = U = L^2(Q_\infty) \cap L^\infty(Q_\infty)$. By $(H4')$ and Lemma \ref{Lemma-stateEq}, equation
\begin{align}
    \frac{\partial y}{\partial t}  + Ay + \Big(f_y[x, t] + \frac{1}{\varepsilon} \hat g_y[x, t]\Big)y  =  \hat z_w \quad {\rm in} \ Q_\infty, \quad y(0) = 0 \quad {\rm in} \ \Omega, 
\end{align}
has a unique solution $y_w \in Y$. Define $u_w := \hat z_w - \frac{1}{\varepsilon} \hat g_y[x, t]y_w$ then $w_z := (y_w, u_w) \in Y\times U$ and satisfies the condition $(c_2'')$. Moreover, from (\ref{DNzhat}) we have 
\begin{align}
\label{dd1}
    G(z) - G(\bar z) = \varepsilon \hat z_w = \hat g_y[x, t]y_w + \varepsilon u_w = D_{(y, u)}G(\bar z)(w_z).
\end{align}
Applying the Taylor expansion for $G$ at $\bar z$, there is $\hat a = (y_{\hat a}, u_{\hat a}) = \bar z + \theta(z - \bar z)$, $0 \le  \theta(x, t) \le 1$, such that 
\begin{align}
\label{dd2}
G(z) - G(\bar z) = D_{(y,u)}G(\bar z)(z- \bar z) + \frac{1}{2}D_{(y,u)}^2G(\hat a)(z-\bar z)^2. 
\end{align}
It follows from (\ref{dd1}) and (\ref{dd2}) that 
\begin{align}
    \label{dd3}
    D_{(y,u)}G(\bar z)(r_z) = \frac{1}{2}D_{(y,u)}^2G(\hat a)(z-\bar z)^2, 
\end{align}
where $r_z = (y_r, u_r) := w_z - (z - \bar z)$. This implies that 
\begin{align}
    \label{dd4}
    \hat g_y[x, t]y_r + \varepsilon u_r = \frac{1}{2} \hat g_{yy}(x, t, y_{\hat a})(y - \bar y)^2. 
\end{align}
where $y_{\hat a}=\bar y +\theta (y-\bar y)$. 
Since $w_z$ satisfies the condition $(c_2'')$, we have $D_{(y,u)} F(\bar z)(\omega_z) = 0$. Hence,
\begin{align}
\label{dd5}
 D_{(y,u)} F(\bar z)(r_z)  = -  D_{(y,u)} F(\bar z)(z - \bar z).
\end{align}
Since $z, \bar z \in \Phi$, $F(z) = F(\bar z) =0$. We now apply the Taylor expansion for the function $F$ at the point $\bar z$, there is $z_1 = \bar z + \theta_1(z - \bar z)$, $\theta_1 \in [0, 1]$, such that 
\begin{align}
0 =  F(z) - F(\bar z) = D_{(y,u)}F(\bar z)(z- \bar z) + \frac{1}{2}D_{(y,u)}^2F(z_1)(z-\bar z)^2
\end{align}
which implies that 
\begin{align}
\label{dd6}
- D_{(y,u)}F(\bar z)(z- \bar z) = \frac{1}{2}D_{(y,u)}^2F(z_1)(z-\bar z)^2.
\end{align}
Combining (\ref{dd5}) with (\ref{dd6}), we obtain 
\begin{align}
\label{dd7}
 D_{(y,u)} F(\bar z)(r_z) =  \frac{1}{2}D_{(y,u)}^2F(z_1)(z-\bar z)^2,
\end{align}
which is equivalent to
\begin{align}
\label{dd8}
\frac{\partial y_r}{\partial t} + Ay_r + f_y[x, t]y_r - u_r = \dfrac{1}{2}f_{yy}(x, t, y_1)(y - \bar y)^2, \ \ \ y_r(0) = 0,
\end{align}  where $y_1=\bar y +\theta_1 (y-\bar y)$. 
Combining (\ref{dd4}) with (\ref{dd8}), we obtain 
\begin{align}
    &\dfrac{\partial y_r}{\partial t} + Ay_r + \Big(f_y(x, t, \bar y) + \frac{1}{\varepsilon} \hat g_y[x, t]\Big)y_r = \dfrac{1}{2}\Big[f_{yy}(x, t, y_1) + \frac{1}{\varepsilon}\hat g_{yy}(x, t, y_{\hat a})\Big](y - \bar y)^2 \quad {\rm in} \ Q_\infty,    \label{dd9}\\
    &y_r  = 0 \quad {\rm on} \ \Sigma_\infty,  \quad y_r(0) = 0  \quad {\rm in} \ \Omega.  \label{dd9.1}
\end{align}
Note that $\|y_{\hat a}\|_{L^\infty(Q_\infty)}, \|y_1\|_{L^\infty(Q_\infty)}\leq \|\bar y\|_{L^\infty(Q_\infty)} +1 =: M$. Hence there exists $k_M > 0$ such that $\|f_{yy}(\cdot, \cdot, y_1)\|_{L^\infty(Q_\infty)}, \|g_{yy}(\cdot, \cdot, y_{\hat a})\|_{L^\infty(Q_\infty)}\le k_M$.  
Applying Lemma 2.1 to  (\ref{dd9})-(\ref{dd9.1}), we have 
\begin{align}
\label{dd10}
\|y_r\|_{L^2(Q_\infty)} &\le C_1 \left\|\dfrac{1}{2}\Big(f_{yy}(\cdot, \cdot, y_1) + \frac{1}{\varepsilon}\hat g_{yy}(\cdot, \cdot, y_{\hat a})\Big)(y - \bar y)^2 \right\|_{L^2(Q_\infty)}  \nonumber \\ 
&\le C_2\|y-\bar y\|_{L^\infty(Q_\infty)}\| y-\bar y \|_{L^2(Q_\infty)}, 
\end{align}  for some $C_1, C_2 > 0$. 
We now have 
\begin{align}\label{yomega}
&\|y_\omega\|_{L^2(Q_\infty)} = \|(y -\bar y) + y_r\|_{L^2(Q_\infty)} 
 \geq \|y -\bar y \|_{L^2(Q_\infty)} - \|y_r\|_{L^2(Q_\infty)} \nonumber \\
& \geq \|y -\bar y \|_{L^2(Q_\infty)} - C_2\|y-\bar y\|_{L^\infty(Q_\infty)}\| y-\bar y \|_{L^2(Q_\infty)} 
= \big(1 - C_2\| y-\bar y \|_{L^\infty(Q_\infty)}\big)\| y-\bar y \|_{L^2(Q_\infty)} \nonumber \\
&\geq (1 - C_2\varrho)\| y-\bar y \|_{L^2(Q_\infty)},
\end{align} 
whenever $\|y-\bar y\|_{L^\infty(Q_\infty)}\leq \varrho$. 
Let us choose $\varrho \in  (0, 1]$  such that
\begin{align}
    C_2\varrho  \leq \frac{1}{2}, \label{m1} \\
    C_2\|\ell_y[\cdot,\cdot]\|_{L^2(Q_\infty)}\varrho \le \frac{\tau}{6}, \label{m4} \\
    \Big\|\ell_{yy}[\cdot, \cdot]+\varphi f_{yy}[\cdot, \cdot] +  e \hat g_{yy}[\cdot, \cdot]\Big\|_{L^\infty(Q_\infty)}C_2  \big( C_2\varrho+2\big) \varrho \le \frac{\gamma}{12} \label{m2}, \\
    \hat k_M   \left (1  + \|\varphi\|_{L^\infty(Q_\infty)}  +  \|e\|_{L^\infty(Q_\infty)}\right)\varrho  \le \frac{\gamma}{12}, \label{m3} \\ 
    \|\ell_{yy}[\cdot, \cdot]\|_{L^\infty(Q_\infty)} \varrho \le \frac{\tau}{2}, \label{m55} \\
    \hat k_M \varrho \le \frac{\tau}{12}, \label{m55.2}
\end{align}
where positive constant $\hat k_M$ is defined by (\ref{khat}) below. 
With $\varrho$ as above, take any $z = (y,u) \in \Phi$ such that $\|y  -  \bar y\|_{L^2(Q_\infty) \cap L^\infty(Q_\infty)}  \le \varrho \le 1$, we consider the following cases.

\noindent \textbf{Case 1.}  $\omega_z \in \mathcal C^\tau[\bar z]$. 

\noindent Since $z, \bar z \in \Phi$, $F(z) =F(\bar z) = 0$, combining this with the multiplier $e \in N(K_\infty, g[x, t] + \varepsilon \bar u)$, we have
 \begin{align}
J(z)  -J(\bar z) \ge \mathcal L(z, \varphi, e) - \mathcal L(\bar z, \varphi, e). 
\end{align}
Since $\bar z$ satisfies $(i)$-$(iii)$ of Theorem \ref{Theorem 1}, $D_{(y,u)} \mathcal L(\bar z, \varphi, e) = 0$. By the Taylor expansion of the Lagrange function, there exist some $\widetilde z = \bar z + \theta_2(z-\bar z)$ with $\theta_2 \in [0,1]$ such that 
   \begin{align}
J(z)  -J(\bar z) \ge \mathcal L(z, \varphi, e) - \mathcal L(\bar z, \varphi, e) = \frac{1}{2}D_{(y,u)}^2 \mathcal L(\widetilde z, \varphi, e)(z-\bar z)^2.
\end{align}
Using the inequality $a \ge b - |a - b|$ with  $a, b \in \mathbb R$, we get
\begin{align}
&D_{(y,u)}^2 \mathcal L(\widetilde z, \varphi, e)(z-\bar z)^2  \nonumber \\
&\ge D_{(y,u)}^2 \mathcal L(\bar z, \varphi, e)(z-\bar z)^2 - \big|D_{(y,u)}^2 \mathcal L(\widetilde z, \varphi, e)(z-\bar z)^2 - D_{(y,u)}^2 \mathcal L(\bar z, \varphi, e)(z-\bar z)^2\big|.
\end{align}
Moreover, by $(H2)$ and $(H3')$, there exists $\hat k_M > 0$ such that 
\begin{align}
&\bigg|[D_{(y,u)}^2 \mathcal L(\widetilde z, \varphi, e) - D_{(y,u)}^2 \mathcal L(\bar z, \varphi, e)](z-\bar z)^2 \bigg| \nonumber \\
&= \bigg|\int_{Q_\infty}[\ell_{yy}(x,t, \widetilde y) - \ell_{yy}(x,t, \bar y)](y - \bar y)^2dxdt + \int_{Q\infty} \varphi[f_{yy}(x, t, \widetilde y) - f_{yy}(x, t, \bar y)] (y - \bar y)^2dxdt \nonumber \\ &+ \int_{Q_\infty}  e [\hat g_{yy}(x, t, \widetilde y) - \hat g_{yy}(x, t, \bar y)]  (y - \bar y)^2dxdt \bigg| \le \int_{Q\infty}\big|[\ell_{yy}(x,t, \widetilde y) - \ell_{yy}(x,t, \bar y)]\big|(y - \bar y)^2dxdt \nonumber \\  
&+   \int_{Q_\infty}\big|\varphi[f_{yy}(x, t, \widetilde y) - f_{yy}(x, t, \bar y)] \big| (y - \bar y)^2dxdt +   \int_{Q_\infty}\big|e[\hat g_{yy}(x, t, \widetilde y) - \hat g_{yy}(x, t, \bar y)] \big| (y - \bar y)^2dxdt \nonumber \\
&\le \hat k_M \varrho  \left (1  + \|\varphi\|_{L^\infty(Q_\infty)}  +  \|e\|_{L^\infty(Q_\infty)}\right)   \|y  -\bar y\|_{L^2(Q_\infty)}^2
\le \frac{\gamma}{12}\|y  -\bar y\|_{L^2(Q_\infty)}^2.  \label{khat}
\end{align} Here the last inequality follows from (\ref{m3}). 
Hence 
\begin{align}
\label{o1}
J(z)  -J(\bar z) \ge  \frac{1}{2}D_{(y,u)}^2 \mathcal L(\bar z, \varphi, e)(z-\bar z)^2 -  \frac{\gamma}{24}\|y  -\bar y\|_{L^2(Q_\infty)}^2.
\end{align}
Using the equality $z - \bar z  = \omega_z - r_z$, we have 
\begin{align}
&D_{(y,u)}^2 \mathcal L(\bar z, \varphi, e)(z-\bar z)^2 = D_{(y,u)}^2 \mathcal L(\bar z, \varphi, e)(\omega_z - r_z)^2 \nonumber\\
&=D_{(y,u)}^2 \mathcal L(\bar z, \varphi, e)\omega_z^2 - [2D_{(y,u)}^2 \mathcal L(\bar z, \varphi, e)(\omega_z, r_z) - D_{(y,u)}^2 \mathcal L(\bar z, \varphi, e)r_z^2] \nonumber \\
&\geq D_{(y,u)}^2 \mathcal L(\bar z, \varphi, e)\omega_z^2 - \big|2D_{(y,u)}^2 \mathcal L(\bar z, \varphi, e)(\omega_z, r_z) - D_{(y,u)}^2 \mathcal L(\bar z, \varphi, e)r_z^2\big|. \label{1.2}
\end{align}
Since  $\omega_z \in \mathcal C^\tau[\bar z]$, we have from \eqref{StrongSOC}, \eqref{yomega} and (\ref{m1}) that 
\begin{align}
\label{o2}
D_{(y,u)}^2 \mathcal L(\bar z, \varphi, e)\omega_z^2 \geq \gamma\| y_\omega\|_{L^2(Q_\infty)}^2\geq \frac{\gamma}{4} \|y-\bar y\|^2_{L^2(Q_\infty)}. 
\end{align}
Note that $2\omega_z-r_z = \big(y_r + 2(y-\bar y), u_r + 2(u-\bar u)\big)$. 
It follows that
\begin{align}
    &\bigg|2D_{(y,u)}^2 \mathcal L(\bar z, \varphi, e)(\omega_z, r_z) - D_{(y,u)}^2 \mathcal L(\bar z, \varphi, e)r_z^2\bigg|   = \big| D_{(y,u)}^2 \mathcal L(\bar z, \varphi, e)(2\omega_z-r_z, r_z)\big| \notag\\
&=\bigg| \int_{Q_\infty} \Big[(\ell_{yy}[x, t]+\varphi f_{yy}[x, t] +  e \hat g_{yy}[x, t])(y_r + 2(y-\bar y)) y_r \Big] dxdt\bigg|\notag\\
&\le \hat C \Big(\|y_r\|_{L^2(Q_\infty)}+2\|y-\bar y\|_{L^2(Q_\infty)}\Big)\|y_r\|_{L^2(Q_\infty)} \notag\\
&\le \hat C \bigg( C_2\|y-\bar y\|_{L^\infty(Q_\infty)}\|y-\bar y\|_{L^2(Q_\infty)}+2\|y-\bar y\|_{L^2(Q_\infty)}\bigg) C_2\|y-\bar y\|_{L^\infty(Q_\infty)}\|y-\bar y\|_{L^2(Q_\infty)} \notag\\
&\le \hat C C_2  \big( C_2\varrho+2\big)\varrho \|y-\bar y\|^2_{L^2(Q_\infty)}, 
\end{align}  where $\hat C := \Big\|\ell_{yy}[\cdot, \cdot]+\varphi f_{yy}[\cdot, \cdot] +  e \hat g_{yy}[\cdot, \cdot]\Big\|_{L^\infty(Q_\infty)}$.
From this and (\ref{m2}), we get 
\begin{align}
\label{o3}
    \bigg|2D_{(y,u)}^2 \mathcal L(\bar z, \varphi, e)(\omega_z, r_z) - D_{(y,u)}^2 \mathcal L(\bar z, \varphi, e)r_z^2\bigg| \le \frac{\gamma}{12}\|y-\bar y\|^2_{L^2(Q_\infty)}.
\end{align}
Combining (\ref{o1}), (\ref{o2}) and  (\ref{o3}) we obtain
\begin{align}
    J(z) - J(\bar z)     \ge \frac{1}{2}\left(\frac{\gamma}{4} - \frac{\gamma}{12}  - \frac{\gamma}{12}\right)\| y- \bar y\|_{L^2(Q_\infty)}^2 \ge \frac{\gamma}{24}\| y- \bar y\|_{L^2(Q_\infty)}^2, 
\end{align} which implies that (\ref{KQC}) is valid for all $\kappa \in (0, \frac{\gamma}{12}]$.

\noindent \textbf{Case 2}.   $\omega_z = (z -\bar z) + r_z  \notin \mathcal C^\tau[\bar z]$. 

A Taylor expansion of the objective functional $J$ at $\bar z$  yields the existence of $\theta_3 \in [0,1]$ such that 
\begin{align}
    J(z) - J(\bar z) = D_{(y,u)} J(\bar z)(z-\bar z) + \frac{1}{2}D_{(y,u)}^2J(\widehat z)(z-\bar z)^2,
\end{align}
where $\widehat z = \bar z  + \theta _3(z - \bar z)$. Since $z-\bar z = \omega_z - r_z$,
\begin{align}
\label{CC1.1}
    J(z) - J(\bar z) =  D_{(y,u)} J(\bar z)(\omega_z) - D_{(y,u)} J(\bar z)(r_z) + \frac{1}{2}D_{(y,u)}^2J(\widehat z)(z-\bar z)^2.
\end{align}
Again, use the technique $a = b - (b-a) \ge b - |b-a|$ for all real numbers $a, b$, we have 
\begin{align}
\label{CC1.2}
    D_{(y,u)}^2J(\widehat z)(z-\bar z)^2 \ge  D_{(y,u)}^2J(\bar z)(z-\bar z)^2 - \bigg|[D_{(y,u)}^2J(\widehat z) - D_{(y,u)}^2J(\bar z)](z-\bar z)^2\bigg|.
\end{align}
Also, we have
\begin{align}
\label{CC1.3}
&\bigg|[D_{(y,u)}^2 J(\hat z) - D_{(y,u)}^2 J(\bar z)](z-\bar z)^2 \bigg| = \bigg|\int_{Q_\infty}[\ell_{yy}(x,t, \hat y) - \ell_{yy}(x,t, \bar y)](y - \bar y)^2dxdt \bigg| \nonumber \\
& \leq \int_{Q_\infty}\big|[\ell_{yy}(x,t, \hat y) - \ell_{yy}(x,t, \bar y)]\big|(y - \bar y)^2dxdt  \le \hat k_M \varrho\|y - \bar y\|_{L^2(Q_\infty)}^2.
\end{align}
We  deduce from (\ref{CC1.1}), (\ref{CC1.2}) and (\ref{CC1.3}) that
\begin{align}
\label{p1}
    J(z) - J(\bar z)  \ge D_{(y,u)} J(\bar z)(\omega_z) - D_{(y,u)} J(\bar z)(r_z) + \frac{1}{2}D_{(y,u)}^2J(\bar z)(z-\bar z)^2 - \frac{\hat k_M \varrho}{2}\|y - \bar y\|_{L^2(Q_\infty)}^2.
\end{align}
By the definition of $\omega_z$, we have $\omega_z$ satisfies the condition $(c_2'')$ and $D_{(y,u)} G(\bar z) (\omega_z) \in T(K_\infty, G(\bar z))$, which implies that the condition $(c_3'')$ is valid. But $\omega_z  \notin \mathcal C^\tau[\bar z]$, it follows from the definition of $\mathcal C^\tau[\bar z]$ that
\begin{align}
\label{p2}
D_{(y,u)} J(\bar z)(\omega_z) > \tau \| y_\omega\|_{L^2(Q_\infty)} \ge \frac{\tau}{2}\| y - \bar y\|_{L^2(Q_\infty)}.
\end{align} Here the last inequality in (\ref{p2}) follows from (\ref{yomega}) and (\ref{m1}). For the second term in (\ref{p1}) we have 
\begin{align}
    | D_{(y,u)} J(\bar z)(r_z) | &= \bigg|\int_{Q_\infty}\ell_y[x,t]y_r(x,t)dxdt\bigg| 
    \le \int_{Q_\infty}|\ell_y[x,t]y_r(x,t)|dxdt  \nonumber \\ 
    &\le \|\ell_y[\cdot,\cdot]\|_{L^2(Q_\infty)}   \|y_r\|_{L^2(Q_\infty)}  \le C_2\|\ell_y[\cdot,\cdot]\|_{L^2(Q_\infty)}\varrho \|y - \bar y\|_{L^2(Q_\infty)}.
\end{align}
Combining this with (\ref{m4}), we get 
\begin{align}
\label{p3}
    D_{(y,u)} J(\bar z)(r_z) \le \frac{\tau}{6}\|y - \bar y\|_{L^2(Q_\infty)}.
\end{align}
Since $\|y  -  \bar y\|_{L^2(Q_\infty) \cap L^\infty(Q_\infty)}  \le \varrho$, we have 
\begin{align}
\label{p4.0}
    \left|D_{(y,u)}^2J(\bar z)(z-\bar z)^2\right| &= \left|\int_{Q_\infty}\ell_{yy}[x,t](y - \bar y)^2dxdt\right| \nonumber \\
    &\le \|\ell_{yy}[\cdot, \cdot]\|_{L^\infty(Q_\infty)} \|y -  \bar y\|^2_{L^2(Q_\infty)} 
    \le \|\ell_{yy}[\cdot, \cdot]\|_{L^\infty(Q_\infty)} \varrho \|y -  \bar y\|_{L^2(Q_\infty)}.       
\end{align}
It follows from (\ref{p4.0}) and (\ref{m55}) that 
\begin{align}
\label{p4}
    D_{(y,u)}^2J(\bar z)(z-\bar z)^2 \ge   -  \|\ell_{yy}[\cdot, \cdot]\|_{L^\infty(Q_\infty)} \varrho \|y -  \bar y\|_{L^2(Q_\infty)}  \ge - \frac{\tau}{2}\|y -  \bar y\|_{L^2(Q_\infty)}.  
\end{align}
From (\ref{p1}), (\ref{p2}), (\ref{p3}) and (\ref{p4}), we get 
\begin{align}
    J(z) - J(\bar z)  &\ge \left(\frac{\tau}{2}  -  \frac{\tau}{6}  - \frac{\tau}{4}\right)\| y - \bar y\|_{L^2(Q_\infty)}
     - \frac{\hat k_M \varrho}{2}\| y - \bar y\|_{L^2(Q_\infty)}^2  \nonumber \\
     &=  \frac{\tau}{12}\| y - \bar y\|_{L^2(Q_\infty)}
     - \frac{\hat k_M \varrho}{2}\| y - \bar y\|_{L^2(Q_\infty)}^2.
\end{align}
Since $\| y - \bar y\|_{L^2(Q_\infty)} \le \varrho \le 1$, $\| y - \bar y\|_{L^2(Q_\infty)}  \ge \| y - \bar y\|^2_{L^2(Q_\infty)}$. Combining this with (\ref{m55.2}), we obtain       
\begin{align}
    J(z) - J(\bar z)  \ge   \frac{\tau}{12}\| y - \bar y\|^2_{L^2(Q_\infty)}
     - \frac{\tau}{24}\| y - \bar y\|_{L^2(Q_\infty)}^2 =  \frac{\tau}{24}\| y - \bar y\|^2_{L^2(Q_\infty)}, 
\end{align}  which implies that (\ref{KQC}) is valid for all $\kappa \in (0, \frac{\tau}{12}]$.    
This completes the proof of the theorem. 
\end{proof}

{\renewcommand{\baselinestretch}{0.9}\selectfont

}

\end{document}